\documentclass[11pt]{amsart}

\usepackage{amsmath,amssymb,amsthm,mathrsfs}
\usepackage[margin=1.1in]{geometry}
\usepackage{enumerate}
\usepackage[colorlinks=true,linkcolor=blue,citecolor=blue,urlcolor=blue]{hyperref}

\newtheorem{theorem}{Theorem}[section]
\newtheorem{proposition}[theorem]{Proposition}
\newtheorem{lemma}[theorem]{Lemma}
\newtheorem{corollary}[theorem]{Corollary}
\theoremstyle{remark}
\newtheorem{remark}[theorem]{Remark}
\theoremstyle{definition}

\numberwithin{equation}{section}

\newcommand{\R}{\mathbb{R}}
\newcommand{\C}{\mathbb{C}}
\newcommand{\Sph}{\mathbb{S}^2}

\newcommand{\cA}{\mathcal{A}}
\newcommand{\cB}{\mathcal{B}}

\newcommand{\cD}{\mathcal{D}}
\newcommand{\cE}{\mathcal{E}}
\newcommand{\cF}{\mathcal{F}}

\newcommand{\cI}{\mathcal{I}}
\newcommand{\cL}{\mathcal{L}}
\newcommand{\cM}{\mathcal{M}}
\newcommand{\cP}{\mathcal{P}}
\newcommand{\cS}{\mathcal{S}}

\renewcommand{\Re}{\operatorname{Re}}
\renewcommand{\Im}{\operatorname{Im}}
\newcommand{\sgn}{\operatorname{sgn}}
\newcommand{\diag}{\operatorname{diag}}
\newcommand{\Sym}{\operatorname{Sym}}
\newcommand{\supp}{\operatorname{supp}}
\newcommand{\rad}{\mathrm{rad}}
\newcommand{\one}{\mathbf{1}}
\newcommand{\Pg}{P_{\mathrm g}}
\newcommand{\Pb}{P_{\mathrm b}}

\begin{document}

\title[Blow-up for  Dirac ]{Blow-up  for a 3D cubic Dirac equation}

\author[S. Dong]{Shijie Dong}
\address{Shenzhen International Center for Mathematics, and Department of Mathematics, Southern University of Science and Technology, 518055 Shenzhen, P.R. China.}
\email{dongsj@sustech.edu.cn}

\author[J. Zhao]{Jingya Zhao}
\address{State Key Laboratory of Mathematical Sciences, Academy of Mathematics and Systems Science, Chinese Academy of Sciences, Beijing 100190, China}
\email{zhaojingya@amss.ac.cn}


\begin{abstract}
We consider the cubic Dirac equation of Soler model in three space dimensions, which is supercritical with respect to its conserved charge, with zero or nonzero mass $m$. For every $T>0$ with $|m|T\le1$ we construct smooth compactly supported initial data whose maximal smooth solution breaks down at some time $T_*\in(0,T]$, with $\|\psi(t)\|_{H^2}\to\infty$ as $t\to T_*$. 

\end{abstract}

\maketitle

\tableofcontents

\section{Introduction}\label{sec:intro}

\subsection{Model problem and main results}

In this paper, we are interested in the formation of singularities for smooth solutions to the cubic Dirac equation in three space dimensions. The equation under consideration is the classical scalar Soler model
\begin{equation}\label{eq:Soler}
i\partial_t\psi=-i\alpha\cdot\nabla\psi+(m+g\psi^\dagger\beta\psi)\beta\psi,\qquad m,g\in\R,\quad g\neq0,
\end{equation}
where $\psi\colon[0,T_*)\times\R^3\to\C^4$ is a commuting four-spinor, and $T_*$ denotes the maximal forward existence time of the smooth solution. We write $\psi^\dagger$ for the Hermitian transpose of $\psi$. Here and throughout the paper, $\alpha=(\alpha_1,\alpha_2,\alpha_3)$ and $\beta$ are Hermitian $4\times4$ matrices satisfying
\[
\{\alpha_j,\alpha_k\}=2\delta_{jk}I,\qquad \{\alpha_j,\beta\}=0,\qquad \beta^2=I,
\]
where $\{A,B\}:=AB+BA$ denotes the anticommutator,
$\delta_{jk}$ is the Kronecker delta, and $I$ is
the $4\times4$ identity matrix.
The nonlinearity in \eqref{eq:Soler} was proposed by Soler \cite{Soler70} as a classical model of a self-interacting spinor field. The scalar $\psi^\dagger\beta\psi$ is Lorentz invariant, and \eqref{eq:Soler} conserves the charge $\|\psi\|_2^2$ and a Hamiltonian which is not coercive.

For $m=0$, the scaling
\[
\psi\longmapsto\lambda^{1/2}\psi(\lambda t,\lambda x)
\]
preserves both \eqref{eq:Soler} and the norm of $\dot H^1(\R^3)$, which is therefore the critical space. For nonzero $m$ the same scaling changes the mass to $\lambda m$. We track this mass explicitly throughout the paper, and in particular all the results below hold for zero and for nonzero mass, and for either sign of the coupling constant $g$.

Our main result reads as follows.

\begin{theorem}[Smooth blow-up for the cubic Soler equation]\label{thm:main}
Let $m,g\in\R$ with $g\neq0$, and let $T>0$ with $|m|T\le1$. There exists an initial datum $\psi_0\in C_c^\infty(\R^3;\C^4)$ such that the maximal smooth solution to \eqref{eq:Soler} with $\psi(0)=\psi_0$ has a lifespan $T_*$ with $0<T_*\le T$, and
\begin{equation}\label{eq:main-blowup}
\int_0^{T_*}\|\psi(t)\|_\infty^2\,dt=\infty,\qquad \lim_{t\uparrow T_*}\|\psi(t)\|_{H^2}=\infty.
\end{equation}
\end{theorem}

We do not need the equality $T_*=T$. The construction places an upper bound on the first singular time; it does not locate the first singularity in the whole space or give an asymptotic profile there (see Remark~\ref{rem:scope}). The proof of Theorem~\ref{thm:main} is completed in Section~\ref{sec:cauchy}.

The data in Theorem~\ref{thm:main} can be chosen to be small in each fixed $H^s$ with $s<1$
and in the other norms specified below, while the singular solution is large in the critical norms.

\begin{corollary}[Thin shells and critical norms]\label{cor:main}
Let $m,g,T$ be as in Theorem~\ref{thm:main}. There are a sequence $a_k\downarrow0$ and data $\psi_0^{(k)}$ as in Theorem~\ref{thm:main}, supported in the shells $\{T(1-2a_k)\le|y|\le T(1+a_k)\}$, such that, for every $1\le p\le\infty$ and $0\le s<1/2+1/p$,
\[
\|\psi^{(k)}_0\|_{W^{s,p}}\le a_k^{1/2+1/p-s-o(1)}\longrightarrow0\qquad(k\to\infty).
\]
In particular, $\|\psi^{(k)}_0\|_{H^s}\to0$ for every $s<1$, $\|\psi^{(k)}_0\|_\infty\to0$, and both the charge and the absolute value of the Hamiltonian of $\psi^{(k)}_0$ tend to zero, while $\|\nabla\psi^{(k)}_0\|_2\to\infty$. 
Moreover, for each fixed $k$, the corresponding solution
$\psi^{(k)}$ on the explicit backward light cone satisfies
\[
\lim_{t\uparrow T}
\|\nabla\psi^{(k)}(t)\|_{L^2(B_{T-t})}=\infty,
\]
whereas, for $X=L^6$ or $L^{6,\infty}$ (the weak $L^6$),
\[
\limsup_{t\uparrow T}
\|\psi^{(k)}(t)\|_{X(B_{T-t})}=\infty,
\qquad
\liminf_{t\uparrow T}
\|\psi^{(k)}(t)\|_{X(B_{T-t})}=0.
\]
These assertions concern the solution determined by the
initial data on $B_T$, independently of a possible earlier
breakdown outside the cone.
\end{corollary}

Corollary~\ref{cor:main} follows from Propositions~\ref{prop:THC} and~\ref{prop:CRBM}, where the size of the gradient and of the critical norms is quantified in terms of the scales of the construction.

\subsection{Relevant results revisited}

The cubic Dirac equation \eqref{eq:Soler} goes back to Soler \cite{Soler70}, and its stationary solitary waves have been studied extensively since the work of Cazenave and V\'azquez \cite{CazenaveVazquez86}; we refer to the monograph of Boussa\"id and Comech \cite{BoussaidComech19} for an overview. For the Cauchy problem in three space dimensions, Escobedo and Vega \cite{EscobedoVega97} proved local well-posedness in $H^s(\R^3)$ for $s>1$, and Machihara, Nakanishi and Ozawa \cite{MNO03} obtained global solutions for small data in $H^s$, $s>1$. The critical case was settled by Bejenaru and Herr \cite{BejenaruHerr15}, who proved global well-posedness and scattering for small data in $H^1(\R^3)$ in the massive case. In two space dimensions the corresponding critical results are due to Bejenaru and Herr \cite{BejenaruHerr16} in the massive case and to Bournaveas and Candy \cite{BournaveasCandy16} in the massless case. Related global results for small solutions of Dirac--Klein--Gordon systems can be found, for example, in \cite{Bachelot88,DLY-CVPDE,DLMY-TAMS,DW-AIHPC}.

All these results concern data which are small in the critical space or above it. Theorem~\ref{thm:main} complements them by showing that smallness below the scaling, such as smallness in $H^s$ for every $s<1$, in $L^\infty$, or in charge and in the absolute value of the Hamiltonian, does not prevent the formation of a singularity in finite time. In particular, smooth solutions of \eqref{eq:Soler} need not exist globally, for either sign of the coupling constant $g$ and for zero or nonzero mass $m$.

The question of whether smallness below the scaling, or a defocusing structure, prevents singularities has been studied intensively for energy supercritical dispersive equations. On the side of global existence, Dong, Wyatt and Zhao \cite{DWZ26} recently constructed global solutions of the energy supercritical wave equation $\partial_t^2\Phi-\Delta\Phi\pm\Phi|\Phi|^{p-1}=0$, $p>5$, in $\R^{1+3}$ for a class of large data consisting of a dispersed piece with large $L^2$ norm and a localized short pulse; these data are large in every homogeneous Sobolev norm $\dot H^s$, $s\ge0$. For the Soler model itself, Dong, Li and Zhao \cite{DLZ26} proved global existence, pointwise decay and scattering for the massless cubic Dirac equation in two and three space dimensions for a class of dispersed large data, which may be large in $L^2$; see also the recent work of Herr-Nakanishi \cite{CHN26}.

On the side of blow-up, Merle, Rapha\"el, Rodnianski and Szeftel \cite{MRRS22} proved finite time blow-up for the energy supercritical defocusing nonlinear Schr\"odinger equation, for smooth radial data. Their solutions are asymptotically self-similar and are obtained from the smooth self-similar imploding profiles of the compressible Euler equations which they constructed in \cite{MRRS22a,MRRS22b}, where they also proved singularity formation for the compressible Navier--Stokes equations. Shao, Wei and Zhang \cite{SWZ24} constructed self-similar imploding solutions of the relativistic Euler equations, and used them in \cite{SWZ25} to prove finite time blow-up from smooth compactly supported data for the complex-valued defocusing supercritical wave equation $\Box u=|u|^{p-1}u$ with odd $p$ with $\Box = -\partial_{tt}+\Delta$, for $d=4$, $p\ge29$ and for $d\ge5$, $p\ge17$. Buckmaster and Chen \cite{BuckmasterChen24} obtained the septic case $p=7$ in $\R^{4+1}$ by a computer-assisted construction of the imploding profile. For the real-valued equation, Cadiot, Ionescu and Palasek \cite{CIP26} constructed finite time blow-up from smooth compactly supported data for the defocusing energy supercritical wave equation $\partial_t^2u-\Delta u+u^p=0$ when $p=3$, $d\ge9$, when $p=5$, $d\ge7$, and when $p=7$, $d\ge6$, using discretely self-similar profiles which are periodic in self-similar time and are verified by a computer-assisted argument. Shao, Wei and Zhang \cite{SWZ26} proved finite time blow-up for the real-valued scalar equation for every $d\ge4$ and every odd $p\ge p_0$, with $p_0$ independent of the dimension.

Earlier, Tao developed cascade constructions of finite time blow-up for an averaged Navier--Stokes equation \cite{Tao16NS} and for supercritical defocusing nonlinear wave and Schr\"odinger systems \cite{Tao16NLW,Tao18NLS}. The mechanism of the present paper is also a cascade: the solution concentrates at a sequence of ever finer scales, and each stage of the construction produces the next one. Unlike the self-similar constructions above, it involves no profile equation. The amplification comes from the cubic coupling between two incoming chiral beams and a third wave along a null ray, and the main difficulty is to control the large growth available to all other perturbations.

Regarding large data global wellposedness for supercritical PDE's, one refers to the remarkable results of Li \cite{Li2021}, Wang \cite{Wang2026}, etc.

\subsection{Key ingredients and structure of proof}

We reverse time and space and work on the backward light cone $K=\{0\le|x|\le t\le2\}$, on which we solve the auxiliary equation \eqref{eq:FSTA1} towards smaller $t$. The original problem \eqref{eq:Soler} is recovered by the dilation and reflection \eqref{eq:SMC10}. We proceed in four steps.

\medskip
\noindent\textbf{Step 1. A sharp growth rate along null rays.} Let $P_\omega=(I+\alpha\cdot\omega)/2$. Projecting the linearization of \eqref{eq:FSTA1} onto the ray $\{x=t\omega\}$, we obtain the ray equation
\[
T'=2hJbb^tT,\qquad b=\sqrt{\zeta(t)}\beta P_{-\omega}u(t,t\omega),\qquad J=-iI,
\]
for a real-linear transfer $T$ (see \eqref{eq:GNT1}). The symmetric part of the generator has norm exactly $|h||b|^2$ by \eqref{eq:RTPA11}. Thus the incoming trace $b$ of the background bounds the growth of both forward and backward transfers by $\exp(|h|\int|b|^2)$. We construct an explicit trace $b_*$, consisting of four signed pieces of a rotating profile, which attains this bound on one complex line and has total rate $8\pi N$ (see \eqref{eq:RTPA2}--\eqref{eq:RTPA3}). This permits a terminal addition of size $\exp(-8\pi M+o(M))$ at inverse thickness $\exp((1+o(1))\sqrt M)$ as in \eqref{eq:SMC1}. The gain makes every fixed derivative order summable on the initial ball. The next trace has much larger size and takes place much closer to the vertex.

\medskip
\noindent\textbf{Step 2. Two nearly real beams producing a prescribed trace.} The trace $b_*$ at the receiving pole is produced by a pair of thin chiral free waves coming from two source directions. After an axial boost followed by a fixed Lorentz map \eqref{eq:BMG1}, the two source centers become antipodal and their polarizations become real up to a common phase. In these coordinates the real subspaces of the equation in two space dimensions give an almost triangular linearization, and the remaining direction is handled by thin angular supports and a weight constructed from the free wave along causal paths. This leads to the polynomial stability estimate of Proposition~\ref{prop:RSTP3} and its Gevrey version, Proposition~\ref{prop:RGEV2}. The real profiles are calibrated by the true axial transfer of the preceding solution in Proposition~\ref{prop:BCH}.

\medskip
\noindent\textbf{Step 3. Transmission through the preceding solution.} A new pulse must be propagated through the old field from the initial face down to the region where the new beams interact. The sharp exterior estimate of Proposition~\ref{prop:SBM8} controls this transmission with the exact exponential ray cost of Step~1, with factorial weights on all derivatives. The matching argument of Proposition~\ref{prop:BEN} passes from physical coordinates to the boosted frame on a spacelike face, and the path estimate of Proposition~\ref{prop:FAR4} on the long tail hands the pulse over to the weighted estimate of Proposition~\ref{prop:RGEV2} inside a cone of polynomial height. This last estimate uses a splitting over the reals, with the $N^2$-th and higher transverse orders treated as full spinors. Together these estimates keep the error smaller than any inverse power of $N$.

\medskip
\noindent\textbf{Step 4. Iteration.} Proposition~\ref{prop:BRT} recovers the physical derivative bounds and the comparison along rays needed to repeat the argument. The induction is carried out in Proposition~\ref{prop:SMC}, with constants uniform in the step, and shows that the limit is smooth away from the vertex but unbounded on the side of the cone near the vertex.

\medskip
Symbols for large integers and exponents are local to the individual estimates. Their values in the iteration are fixed in \eqref{eq:SMC1} and in the proof of Proposition~\ref{prop:SMC}.

\subsection{Organisation}

The rest of this paper is organised as follows. In Section~\ref{sec:free}, we introduce the auxiliary equation, the charge identity, the radiation representation of free waves and the path norms. In Section~\ref{sec:extremal}, we introduce the simultaneous derivatives, derive the projected ray equation, and construct the extremal transfer. In Sections~\ref{sec:poly} and~\ref{sec:gevrey}, we prove the stability estimates for two nearly real incoming beams. Section~\ref{sec:far} treats the propagation from a distant face to the two-beam interaction, and Section~\ref{sec:transmission} the transmission through the preceding solution. In Sections~\ref{sec:trace} and~\ref{sec:calibrate}, we choose the new pair of beams so that it produces an exactly prescribed trace at the pole. Section~\ref{sec:matching} matches the transmitted wave to its free pulse on a boosted face, and Section~\ref{sec:recovery} recovers the physical derivatives. The iteration is carried out in Section~\ref{sec:iteration}, and Theorem~\ref{thm:main} is proved in Section~\ref{sec:cauchy}. Finally, in Sections~\ref{sec:shells} and~\ref{sec:critical}, we prove the statements of Corollary~\ref{cor:main}.

\subsection{Notation}

We write $L=\partial_t+\alpha\cdot\nabla$ and $U_0(t)=e^{-t\alpha\cdot\nabla}$ for the free massless evolution, $P_\omega=(I+\alpha\cdot\omega)/2$ for $\omega\in\Sph$, and $S_v=v^\dagger\beta v$. We use the chiral representation $\alpha_i=\diag(\sigma_i,-\sigma_i)$, with $\sigma_i$ the Pauli matrices and $\beta$ interchanging the two blocks. Spinor spaces are regarded as real vector spaces with the inner product $\Re(y^\dagger z)$ when pairing with real-linear operators, and norms of matrices are operator norms unless indicated otherwise. We denote by $B_R$ the open ball of radius $R$ centered at the origin. We write $A\lesssim B$ if $A\le CB$ for some constant $C>0$, and $A\asymp B$ if both $A\lesssim B$ and $B\lesssim A$ hold. In the estimates involving a large integer $N$, a bound $CN^C$ denotes a polynomial cost with fixed constants, and in Sections~\ref{sec:transmission}--\ref{sec:iteration} a bound $P^C$ refers to the convention of \eqref{eq:SBM1}. Several symbols ($M$, $N$, $P$, $T$, $J$, $\gamma$) are local to the individual sections, as indicated there.
\section{Free radiation, the charge and a projected equation}\label{sec:free}
%

In this section we introduce the auxiliary equation on a backward light cone, together with the charge identity, the radiation representation of free waves and the path norms used throughout the paper. We also record the ray equation for the projected linearization and a symmetry of \eqref{eq:Soler}.

Let $\zeta$ be a fixed smooth function, equal to one for $t\le1$ and zero for $t\ge2$, with $0\le\zeta\le1$. We use the auxiliary equation
\begin{equation}\label{eq:FSTA1} %
Lv=-i\zeta(t)\beta(\mu+hv^\dagger\beta v)v,\qquad |\mu|\le1,\qquad L=\partial_t+\alpha\cdot\nabla.
\end{equation}
Here $\mu,h$ are real, $h\neq0$, and $S_v=v^\dagger\beta v$. We choose $\zeta$ Gevrey of order two, for example the decreasing tail integral of a nonnegative Gevrey bump of integral one supported in $(1,2)$, as used in \eqref{eq:BMG11}. We run \eqref{eq:FSTA1} towards smaller $t$ on $K=\{0\le|x|\le t\le2\}$. Only the part $t\le1$ will be used in the final Cauchy problem. We use the real inner product $\Re(y^\dagger z)$ when pairing with a real-linear operator. Norms of matrices are operator norms unless indicated otherwise.

\subsection{Charge and continuation}

\begin{lemma}[Charge identity]\label{lem:charge}
Let $Ly=f$ and $P_\omega=(I+\alpha\cdot\omega)/2$. Then for $0\le d<t\le b$,
\begin{equation}\label{eq:SCQB1} %
\begin{aligned}
\|y(t)\|_{L^2(B_{t-d})}^2&+2\int_t^b\int_{\Sph}|P_{-\omega}y(s,(s-d)\omega)|^2(s-d)^2\,d\omega\,ds\\
&=\|y(b)\|_{L^2(B_{b-d})}^2
-2\int_t^b\int_{B_{s-d}}\Re(y^\dagger f).
\end{aligned}
\end{equation}
The measure in the last integral is $dx\,ds$.
\end{lemma}

\begin{proof}
This follows from the identity $\partial_t|y|^2+\operatorname{div}(y^\dagger\alpha y)=2\Re(y^\dagger f)$.
\end{proof}

At a lower spacelike graph $s=\varphi(x)$ the slice density with measure $dx$ becomes $|y|^2-\nabla\varphi\cdot(y^\dagger\alpha y)$, which controls $(1-|\nabla\varphi|)|y|^2$. The identity \eqref{eq:SCQB1} applies in all translated cones and after summing arrays. In particular it gives domain of dependence for differences of smooth solutions by Gronwall's inequality.

We use the following continuation argument on bounded portions of cones away from the vertex. A uniform spatial $H^2$ bound on the balls suffices. We extend data from a slice to space with comparable $H^2$ norm and solve by local iteration as in \eqref{eq:SMC12}. The available time has a positive lower bound when the radii range in a compact subinterval of $(0,\infty)$, and finite speed of propagation makes the solution independent of the extension on the smaller cone. For a smooth extension bounded in any one fixed $H^k$, we reflect radially near the sphere using a linear combination of values at inward distances $l\rho$, $l=1,\dots,k+1$, with coefficients $c_l$ satisfying $\sum_lc_l(-l)^j=1$ for $0\le j\le k$. The Vandermonde matrix is invertible. We cut off inside a collar of relative width $1/(2k+4)$. This matches through order $k$, with the stated norm control, by a change of variables. We correct all higher missing jets by the series in the proof of \eqref{eq:SMC12} starting at order $k+1$, with arbitrarily small cost in $C^k$. This also justifies continuation through the vertex from sufficiently small data on a fixed ball.

\subsection{The radiation representation}

Put $L=\partial_t+\alpha\cdot\nabla$, $U_0(t)=e^{-t\alpha\cdot\nabla}$, and $P_\omega=(I+\alpha\cdot\omega)/2$ for $\omega\in\Sph$. The matrices satisfy $\{\alpha_j,\alpha_k\}=2\delta_{jk}I$, $\{\alpha_j,\beta\}=0$, $\beta^2=I$, and are Hermitian. We use ordinary area on the unit sphere. With unitary Fourier transforms in space and in the one-dimensional coordinate $q$, we put
\begin{equation}\label{eq:FRPA1} %
\widehat{\cA f}(k,\omega)=k^2P_\omega\widehat f(k\omega).
\end{equation}

\begin{lemma}\label{lem:radiation}
The map $\cA$ is an isometry of $\dot H^1(\R^3)$ onto the subspace $P_\omega L^2(\R\times\Sph)$. More generally,
\begin{equation}\label{eq:FRPA2} %
\begin{aligned}
\||D|^\sigma f\|_2&=\||k|^{\sigma-1}\widehat{\cA f}\|_2,\\
U_0(t)f(x)&=\frac1{2\pi}\int_{\Sph}\cA f(x\cdot\omega-t,\omega)\,d\omega.
\end{aligned}
\end{equation}
\end{lemma}

\begin{proof}
We use signed polar coordinates. Each $\xi\neq0$ has the two preimages with $k=\pm|\xi|$, which give complementary projections. The inverse is obtained by summing their values divided by $|\xi|^2$. The second line of \eqref{eq:FRPA2} follows by Fourier inversion, first for smooth functions with compact Fourier support away from zero. It holds also for smooth compact radiation profiles, by absolute integrability of their Fourier transforms in $q$.
\end{proof}

\subsection{Path and charge norms}

We write $\rho(v)=|v|^2$, $j(v)=v^\dagger\alpha v$, and for a time interval $I=[a,b]$ we set
\begin{equation}\label{eq:FRPA3} %
\begin{aligned}
d(v,w)^2&=\rho(v)\rho(w)-j(v)\cdot j(w),\\
X_I(w)^2&=\sup_\gamma\int_Iw(t,\gamma(t))^\dagger(I_4-\alpha\cdot\dot\gamma(t))w(t,\gamma(t))\,dt,\\
\cF_I(v)^2&=\|v(a)\|_2^2+\iint_{I\times\R^3}|\partial_t\rho(v)+\operatorname{div}j(v)|.
\end{aligned}
\end{equation}
Here $I_4$ is the identity and the paths are smooth with speed strictly less than one. The spatial norm $\dot H^1$ uses the $L^6$ representative. At first all the fields are smooth and have finite Sobolev norms. For piecewise smooth fields the integral for $X$ ignores the join times. Since $|j(v)|\le\rho(v)$, both $X$ and $d(v,\cdot)$ are seminorms. The path norm decreases on restriction, by extending a path and smoothing its corners. Its square on a whole interval is at most the sum over a partition. Null line segments are allowed by approximation.

\begin{lemma}\label{lem:FRPA4}
We have
\begin{equation}\label{eq:FRPA4} %
\begin{aligned}
|v^\dagger\beta w|&\le d(v,w),\\
d(a,b)d(c,e)&\le d(a,c)d(b,e)+d(a,e)d(b,c),\\
\|d(v,w)\|_{L^2(I\times\R^3)}&\le\cF_I(v)X_I(w).
\end{aligned}
\end{equation}
\end{lemma}

\begin{proof}
For the first inequality we take $\omega$ parallel to $j(v)$, arbitrary if this is zero, and use $\beta P_\omega=P_{-\omega}\beta$. The squared pairing is bounded by $2(|P_\omega v|^2|P_{-\omega}w|^2+|P_{-\omega}v|^2|P_\omega w|^2)=d(v,w)^2$.

For the second inequality, we complete the four velocities $j(v)/\rho(v)$ to unit vectors in $\R^7$ with a separate extra coordinate for each. Their pairwise distances are $\sqrt2\,d(v,w)/(|v||w|)$. We then apply the Euclidean Ptolemy inequality, which follows by inversion in one point and the triangle inequality. Zero vectors and coincident points follow by continuity.

For the last inequality, we first let $v$ be compactly supported in space and transport $\rho(v)+\kappa$ by the smooth velocity $j(v)/(\rho(v)+\kappa)$, with $\kappa>0$, on a ball containing its support. Along each path the density times the flow Jacobian equals the initial density plus the integral of the defect in \eqref{eq:FRPA3} times the Jacobian. We replace the defect by its absolute value, and integrate the nonnegative path integrand of $w$ against these masses. Each initial or new mass has cost at most $X_I(w)^2$. Changing variables back bounds the integral of $d(v,w)^2+\kappa|w|^2$ on this ball by $(\cF_I(v)^2+\kappa|\mathrm{ball}|)X_I(w)^2$. We then let $\kappa\downarrow0$. A spatial cutoff of $v$ at radius $R$ costs an added defect at most $C|I|R^{-1}\sup_I\|v(t)\|_2^2$. Exhausting space proves the claim.
\end{proof}

For a free test field $v$ the charge cost $\cF_I(v)^2$ is its initial $L^2$ norm squared.

\subsection{One free path}

\begin{lemma}\label{lem:FRPA5}
For $f$ with smooth compact radiation $F=\cA f$,
\begin{equation}\label{eq:FRPA5} %
X_I(U_0f)\le(2\pi)^{-1}\int_{\Sph}\|F(\cdot,\omega)\|_{L^2_q}\,d\omega.
\end{equation}
\end{lemma}

\begin{proof}
By the Clifford relations $P_\omega\alpha_jP_\omega=\omega_jP_\omega$, so the factor from the path matrix in the squared norm of the integrand is $1-\omega\cdot\dot\gamma$. This is the absolute Jacobian of $q=\gamma\cdot\omega-t$. We then integrate by Minkowski's inequality.
\end{proof}

We write $D_af(x)=a^{-1/2}f(x/a)$ for the spatial dilation. Vanishing of the zeroth moment of $F$ in $q$ makes its primitive compact, and in particular gives $f\in L^2$ by \eqref{eq:FRPA2}.

\subsection{Spin coordinates}

In working coordinates the mass and coupling are denoted by $\mu$ and $h$ with $h\neq0$. We use chiral coordinates $\alpha_i=\diag(\sigma_i,-\sigma_i)$ with $\sigma_i$ the Pauli matrices and $\beta$ interchanging the two blocks. The free massless group preserves each block. With $J=-iI$ and $P_\omega=(I+\alpha\cdot\omega)/2$, the ray matrix on the projected space solves
\begin{equation}\label{eq:GNT1} %
T'=P_\omega F'(u(t,t\omega))P_\omega T=2hJbb^tT,\qquad b=\beta P_{-\omega}u(t,t\omega).
\end{equation}
Here $F(u)=-i\beta(\mu+hu^\dagger\beta u)u$, and the derivative and transpose are real with the real Euclidean metric. This follows from $P_\omega\beta P_\omega=0$. An additional scalar cutoff in the equation also multiplies this generator. A transfer is initialized to the identity at its indicated starting point. Its inverse transports in the opposite direction.

In the stereographic chart
\begin{equation}\label{eq:GNT2} %
\nu(z)=\frac{(2\Re z,2\Im z,1-|z|^2)}{1+|z|^2},\qquad e_+(z)=\frac{(1,z)^t}{\sqrt{1+|z|^2}},\qquad e_-(z)=\frac{(-\bar z,1)^t}{\sqrt{1+|z|^2}},
\end{equation}
the two complex coordinates of $P_{\nu(z)}$ use $e_+$ in the upper and $e_-$ in the lower chiral block. Indeed, these are unit eigenvectors of $\nu(z)\cdot\sigma$ of eigenvalues $+1,-1$. The overlap from an upper source at $z'$ to a lower target at $z$ through $\beta$ has numerator $z'-z$. For a lower source to an upper target it has numerator $-\overline{z'-z}$. Both squared moduli are $(1-\nu(z)\cdot\nu(z'))/2$.

\subsection{A symmetry and its action on projected lines}

We use the two frames $e_+,e_-$ of \eqref{eq:GNT2}, and write $C=\left(\begin{smallmatrix}0&-1\\1&0\end{smallmatrix}\right)$.

\begin{lemma}\label{lem:MVP1}
For $a,b\in\C$ with $|a|^2-|b|^2=1$, the real-linear map on Weyl components
\begin{equation}\label{eq:MVP1} %
(A,B)\longmapsto(aA+bC\bar B,\ aB-bC\bar A)
\end{equation}
preserves the scalar Soler equation for every real mass. It commutes with all $\alpha_j$, with $-i\beta$ as real operators, and with $P_\omega$, and it conjugates the ray matrices in \eqref{eq:GNT1}.
\end{lemma}

\begin{proof}
We have $C\bar\sigma_j=-\sigma_jC$ for the three Pauli matrices, and the scalar $2\Re(A^\dagger B)$ is unchanged since $A^\dagger C\bar A=B^\dagger C\bar B=0$ and $(C\bar B)^\dagger C\bar A=A^\dagger B$. The map commutes with all $\alpha_j$ and with $-i\beta$ as real operators. It also commutes with $P_\omega$, and it conjugates the ray matrices in \eqref{eq:GNT1} by differentiation of the symmetry.
\end{proof}

Since $C\bar e_+=e_-$ and $C\bar e_-=-e_+$, the map \eqref{eq:MVP1} on projected coordinates $w=(w_+,w_-)$ is independent of the angle and equals
\[
H(a,b)w=(aw_+-b\bar w_-,\ aw_--b\bar w_+).
\]
\section{Simultaneous derivatives and the extremal transfer}\label{sec:extremal}
%

In this section we introduce the simultaneous rotations, boosts and scaling, and the arrays of derivatives that are compared with a projected amplitude along null rays. We then show that the symmetric part of the projected linearization gives a sharp growth rate, and construct an explicit trace which attains it.

\subsection{The energy arrays}

We fix $k\ge6$. We write $(s,X)$ for current coordinates, $r=|X|$, and $V$ for the family of simultaneous rotations ($i<j$), boosts and scaling
\[
\Omega_{ij}=X_i\partial_j-X_j\partial_i+\alpha_i\alpha_j/2,\qquad \cB_i=s\partial_i+X_i\partial_s-\alpha_i/2,\qquad \cS=s\partial_s+X\cdot\nabla+1/2.
\]
We write words of these operators as $V^A$, including the empty word. For example,
\begin{equation}\label{eq:SLG4} %
\partial_\mu V^Aw\qquad(0\le\mu\le3,\ |A|\le k)
\end{equation}
is the single derivative array before inserting any scaled translations. Under a constant proper future Lorentz change and its spin action, these rotations and boosts transform by the adjoint action on the Lorentz Lie algebra. This follows by differentiating the conjugated one-parameter subgroups in \eqref{eq:BMG1}, using the same formula there for general determinant-one spin matrices. Scaling commutes with this action. In particular, a word of fixed length costs at most a fixed power of the norms of the matrices and their inverses.

We use $q=(r-s)/a$ and $N=(-1,\omega)$. For projected $B(s,q,\omega)$ we put
\begin{equation}\label{eq:SLG5} %
\cP_a(B)_{\mu,A,B'}=\frac{N_\mu N^{B'}}{r\sqrt a}\,\partial_q^{1+|B'|}\widehat V^AB(s,q,\omega).
\end{equation}
Here $N^{B'}$ is the product of the associated components, and the induced operators are the simultaneous sphere rotations together with
\[
\begin{aligned}
\widehat\cB_i&=s\omega_i\partial_s+\nabla^{S}_i-\omega_iq\partial_q-\omega_i-\alpha_i/2,\\
\widehat\cS&=s\partial_s+q\partial_q-1/2.
\end{aligned}
\]
We use the displayed array only for $B'$ empty. These operators arise on $\sqrt aB(s,q,\omega)/r$ by taking the coefficients of the simultaneous fields at $r=s$ after acting on $q$ and on the radial factor. In particular, the boost acts on $q$ by $-\omega_iq$ and on $r^{-1}$ by $-(s/r)\omega_ir^{-1}$.

\subsection{Free jets and the shell comparison}

The following radiation action holds for smooth compact projected profiles. For the comparison \eqref{eq:FSTA5} we take $F=\cA p$ supported in $-2\le q\le0$, with $\int F\,dq=\int qF\,dq=0$ at every angle. For a free pulse $U_0(t)D_ap$ of profile $F$, each of these fields gives a free pulse of the same scale. The operators on the unscaled profile are
\begin{equation}\label{eq:FSTA3} %
\begin{aligned}
\Omega^\rad_{ab}&=\omega_a\partial_{\omega_b}-\omega_b\partial_{\omega_a}+\alpha_a\alpha_b/2,\\
B^\rad_j&=\nabla^{\Sph}_j-\omega_j(q\partial_q+2)-\alpha_j/2,\\
S^\rad&=q\partial_q+1/2.
\end{aligned}
\end{equation}
The derivatives $a\partial_t$, $a\partial_j$ give $-\partial_q$, $\omega_j\partial_q$. For the boost, in the integral \eqref{eq:FRPA2} we put $q=(x\cdot\omega-t)/a$ and write
\[
(t\omega_j-x_j)/a=-\omega_jq-\nabla^{\Sph}_jq.
\]
Integration by parts on the sphere gives \eqref{eq:FSTA3}, because the divergence of the projected coordinate vector is $-2\omega_j$. The rotations follow by the same integration with a divergence-free vector, and the scaling by direct differentiation. These formulas preserve the projection. For the boost, the component of $\nabla^{\Sph}_jF$ in $P_{-\omega}$ is $(\alpha_j-\omega_j)F/2$, which is cancelled by the spin term. For the rotation we use $[\alpha_a\alpha_b/2,\alpha\cdot\omega]=\alpha_a\omega_b-\alpha_b\omega_a$. The two moment conditions are also preserved by integration by parts.

Since all jets of $\zeta$ at two vanish, differentiation of \eqref{eq:FSTA1} inductively gives the free jets from the Cauchy data there.

For clarity, the leading shell on $B_2$ at the startup time can be read off even for these differentiated fields. If $G$ is the resulting profile from \eqref{eq:FSTA3} and $A$ its compact primitive in $q$, then the corresponding free field at time two differs from
\[
\frac{\sqrt a}{r}A((r-2)/a,\omega)
\]
in gradient norm on $B_2$ by at most
\begin{equation}\label{eq:FSTA5} %
C\sqrt a\sum_{l=0}^1\sup_q\|\partial_q^lG(q,\cdot)\|_{H^1_\omega}.
\end{equation}
Here we take $a<1/4$. Indeed, writing $M_y$ for the normalized circular mean at latitude $y$ about $\omega$, the field on the remaining shell $2-2a\le r\le2$ equals
\[
a^{-1/2}\int_{-1}^1M_yG((ry-2)/a,\cdot)(\omega)\,dy.
\]
Replacing $M_y$ by the identity gives the displayed shell exactly. The $L^2$ operator norm of $M_y$ is at most one, and $\|(M_y-I)g\|_2\le C\sqrt{1-y}\,\|\nabla_\omega g\|_2$ by integration along the geodesics and rotation invariance of the averaged measure. Here $1-y=O(a)$ on the support. The radial derivative brings $y/a$ with $\partial_qG$. The angular derivatives commute with the mean in the rotation basis and use the norm bound alone. Integration in the shell gives \eqref{eq:FSTA5}.

The same estimate holds for the comparison of the spacetime derivative with just $NG((r-2)/a,\omega)/(r\sqrt a)$, after enlarging the constant. In fact the terms from differentiating $1/r$ or in the angular directions cost $O(a\sup_q\|G(q)\|_{H^1})$ in slice norm. The time derivative uses the free equation and $(\alpha\cdot\omega)G=G$. For the radiation primitive the free action of each simultaneous derivative is the hatted action at zero time derivative, since $\partial_q(q\partial_q)=(q\partial_q+1)\partial_q$. At the free terminal face all positive time derivatives of an amplitude transported by \eqref{eq:SLCQ2} vanish.

\subsection{The projected equation}

Let $F(t,x,u)$ be the right hand side of \eqref{eq:FSTA1}, allowing any smooth scalar cutoff $\chi$ in place of $\zeta$. For $B=P_\omega B$ we impose
\begin{equation}\label{eq:SLCQ2} %
\partial_tB=P_\omega GB,\qquad G=F'_u(t,t\omega,u(t,t\omega)).
\end{equation}
Here $t=s$ in \eqref{eq:SLG5}. We write $P=P_\omega$, $Q=I-P$, and compare two solutions $u$, $u+w$. We write $V^\sharp$ for $V$ with the same rotation term, the boost spin matrix changed to $+\alpha_j/2$ and one added to the scaling. The Clifford relations give $LV=V^\sharp L$. In applying $V^\sharp$ to the cubic term one uses the sum of the three placements of $V$ and the ordinary vector derivative on a scalar coefficient. Indeed, rotation spin matrices are skew Hermitian and commute with $\beta$, boost spin matrices are Hermitian and anticommute with $\beta$, and the scaling weights are $3/2$ and $1/2$. In the mass term scaling introduces one extra copy of that term.

We use the hatted operators of \eqref{eq:SLG5} and the same sharp changes of their constant matrices. Directly,
\begin{equation}\label{eq:SLCQ5} %
\widehat V\ \text{preserves the range of }P,\qquad P\widehat V^\sharp f=(\widehat V+c_V)Pf,\qquad [\partial_t,\widehat V]=c_V\partial_t,
\end{equation}
where $c_V$ is zero for rotations, $\omega_j$ for the boost $j$ and one for the scaling. For boosts we use $\nabla^S_jP=(\alpha_j-\omega_j\alpha\cdot\omega)/2$, which gives both the preservation and $P\widehat V^\sharp Q=0$. For rotations we use the simultaneous spin and orbital action.

In $\partial_\mu V^A$ applied to the equation for the difference, with $V^\sharp$ on the source, we keep just the terms with one difference bearing the outside derivative. We replace every such $\partial_\mu V^{A'}w$ by $H_{\mu,A'}=\cP_a(B)_{\mu,A',\varnothing}$, and evaluate the other factors, including differentiated coefficients, at $r=t$ on the background. We denote the sum by $H^F_{\mu,A}$.

\begin{lemma}\label{lem:SLCQ6}
With the above notation,
\begin{equation}\label{eq:SLCQ6} %
PH^F_{\mu,A}=\frac{N_\mu}{r\sqrt a}\partial_q\partial_t\widehat V^AB=PLH_{\mu,A}.
\end{equation}
In particular, the possibly large remaining source $H^F-LH$ lies in the range of $Q$.
\end{lemma}

\begin{proof}
For the first equality, the corresponding profile before taking the $q$ derivatives and multiplying by the $N$ factors is $P(\widehat V^\sharp)^A(GB)$. Indeed, the cone restrictions of the ordinary vector fields differentiate the frozen background and $\chi$ exactly. The additional actions on $q$ and on the radial prefactor in \eqref{eq:SLG5} occur once on both sides of the product rule. In \eqref{eq:SLCQ5} both $\partial_t\widehat V=(\widehat V+c_V)\partial_t$ and $P\widehat V^\sharp=(\widehat V+c_V)P$ iterate in the same order, retaining all derivatives of the variable $c_V$. Now we apply \eqref{eq:SLCQ2}.

For the second equality, the large derivative in $q$ cancels by projection. One also uses $P(\alpha\cdot\nabla_\omega-\alpha\cdot\omega)Z=0$ for every projected $Z$, including the scalar $N$ factors. This identity follows by differentiating $PZ=Z$. For every unit tangent $e$, $P\alpha(e)\partial_eZ=P\alpha(e)(\partial_eP)Z=Z/2$. The two orthonormal tangents therefore supply $Z$, which cancels the radial term. Thus $H^F-LH$ lies in the range of $Q$.
\end{proof}

\subsection{Sharp rate and its realization}

For $b$ in \eqref{eq:GNT1}, the symmetric part of $2hJbb^t$ is $h((Jb)b^t+b(Jb)^t)$, and $b$, $Jb$ are perpendicular with equal length. Thus
\begin{equation}\label{eq:RTPA11} %
\|\Sym(2hJbb^t)\|=|h|\,|b|^2.
\end{equation}
In particular, this rate bounds the growth of both forward and backward propagators. The following explicit profile attains the bound on one complex line. We write $J=-i$ on the projected complex lines and $\varepsilon=\sgn(h)$. We fix a large integer $N$ and choose a real smooth function $f$ of integral square one supported compactly in $(0,1/5)$. We put $t_r=1+r/4$, $0\le r\le3$, and $(\epsilon_0,\epsilon_1,\epsilon_2,\epsilon_3)=(1,-1,-1,1)$, and define
\begin{equation}\label{eq:RTPA2} %
\begin{aligned}
F(t)&=\sqrt{2\pi N/|h|}\sum_{r=0}^3\epsilon_rf(t-t_r),&\qquad \Gamma(t)&=|h|\int_0^tF(s)^2\,ds,\\
O(t)&=\exp(J\varepsilon\Gamma(t)),&\qquad b_*(t)&=F(t)O(t)n_0,
\end{aligned}
\end{equation}
for any fixed unit complex number $n_0$. Thus $\Gamma(3)=8\pi N$ and $O(3)=O(0)=I$. Each of the four intervals contributes $2\pi N$ to $\Gamma$. Hence the four complex pieces of $b_*$ are translates of the same piece with the given signs. The two moments of orders zero and one vanish since $\sum_r\epsilon_r=\sum_r\epsilon_rt_r=0$.

\subsection{The extremal line}

\begin{lemma}\label{lem:RTPA3}
Let $U_*(s,t)$ be the propagator of $y'=2hJb_*b_*^ty$ from $t$ to $s\le t$. Then $\|U_*(s,t)\|=e^{\Gamma(t)-\Gamma(s)}$, and with $v=(n_0-\varepsilon Jn_0)/\sqrt2$,
\begin{equation}\label{eq:RTPA3} %
U_*(s,3)v=e^{\Gamma(3)-\Gamma(s)}O(s)v.
\end{equation}
This is also the upper bound obtained from the symmetric part of the original generator.
\end{lemma}

\begin{proof}
For $y'=2hJb_*b_*^ty$, the vector $O^{-1}y$ solves
\[
(O^{-1}y)'=\varepsilon\Gamma'(t)J(2n_0n_0^t-I)O^{-1}y.
\]
The real matrix multiplying $\Gamma'$ is symmetric with eigenvalues $\pm1$, and $v$ is a unit eigenvector of eigenvalue $-1$. The claims follow.
\end{proof}
\section{Polynomial stability of two nearly real incoming beams}\label{sec:poly}
%

The real invariant subspaces of the equation in two space dimensions give a triangular linearization. In three dimensions we use thin angular supports in the remaining direction and finitely many derivatives in that direction. The highest such derivative is kept as a full spinor. A weight constructed from the free wave along causal paths absorbs the nontriangular terms at the higher orders.

We use the Pauli convention of \eqref{eq:GNT2} and write spinors as pairs of two-spinors. Let $\Pg,\Pb$ be the real orthogonal projections onto
\[
\{(a,ib):a,b\in\R^2\},\qquad \{(ic,d):c,d\in\R^2\},
\]
respectively. Both commute in the real sense with $\alpha_1$, $\alpha_3$ and $-i\beta$, while $\alpha_2$ interchanges the two subspaces. For $u=U+V$ in this splitting,
\[
S_u=2\Re(U^\dagger\beta V).
\]
Thus the two projected cubic sources are $-2ih\beta\Re(U^\dagger\beta V)U$ and $-2ih\beta\Re(U^\dagger\beta V)V$. The second one is quadratic in $V$.

\subsection{Setting}

Let $\mu,h$ be real and $\lambda\ge0$. Fix $k\ge5$, $D>0$, $E>D+14$, and a constant $C_0\ge1$. We use large integers $N$ and write
\begin{equation}\label{eq:RSTP1} %
T=N^D,\quad \epsilon=N^{-E},\quad M=N^2,\quad Y=\epsilon^{-1}\partial_2,\quad w_{l,\alpha}=N^{-4l-|\alpha|}/(l!)^2\quad(0\le l\le M,\ |\alpha|\le k).
\end{equation}
Here $\alpha$ as a multi-index denotes ordinary spatial translations. We take a smooth free massless wave $p$ with radiation $f(q,\nu)$ supported in
\[
-C_0\le q\le-1/C_0,\qquad |\nu_2|\le C_0\epsilon,\qquad \int f(q,\nu)\,dq=0.
\]
We assume the indicated profiles are projected by $P_\nu$ as in \eqref{eq:FRPA1}. Let $f_-$ denote the lower Weyl component, independently of the real splitting above. For $0\le j\le M+k+2$ we assume
\begin{equation}\label{eq:RSTP2} %
\begin{aligned}
|\partial_q^jf|+N^2|\Pb\partial_q^jf|+\lambda^{-1}|\partial_q^jf_-|&\le C_0\sqrt N(C_0N)^j(j!)^2\chi(\nu),\\
\chi\ge0,\qquad \int\chi\le C_0,\qquad \|\chi\|_\infty&\le N^{C_0}.
\end{aligned}
\end{equation}
For $\lambda=0$ we require $f_-=0$ and omit its term. One can reverse the two chiralities by changing the convention for the two real subspaces. Only the smallness of one chirality is used to bound the defect of the free field.

\begin{proposition}\label{prop:RSTP3} %
Let $v$ solve $Lv=-i\beta(\mu+hS_v)v$ from smooth data at $T$ backwards inside $|x|\le t$. Put $z=v-p$ and
\[
e=|\mu|+\lambda+\sum_{l,\alpha}w_{l,\alpha}\|\partial^\alpha Y^lz(T)\|_{L^2(B_T)}.
\]
There are fixed $A,B>0$ depending only on $k,D,E,C_0,h$ such that if $e\le N^{-B}$, then the solution exists smoothly down to zero in this cone, and
\begin{equation}\label{eq:RSTP3} %
\sup_{0<t\le T}\|z(t)\|_{H^k(B_t)}+\sum_{|\alpha|\le k}\|P_{-\omega}\partial^\alpha z(t,t\omega)\|_{L^2(t^2\,dt\,d\omega)}\le N^Ae.
\end{equation}
The constants are independent of the angular derivatives of $f$. In particular, $N^Ae$ may be required to be less than any fixed negative power of $N$ by increasing $B$.
\end{proposition}

\begin{proof}
All unspecified polynomial bounds below are $CN^C$ with a fixed $C$ independent of $B$. We work first on $t_0\le t\le T$, $t_0=1/(4C_0)$. We keep the physical coordinates on the cone and orient the charge argument towards smaller $t$.

\medskip
\noindent\textbf{Step 1. The majorant along paths.} We set $p_{l,\alpha}=w_{l,\alpha}\partial^\alpha Y^lp$, and use the following list of fields:
\[
2^l\Pg p_{l,\alpha},\qquad 2^lM\Pb p_{l,\alpha}.
\]
For a field $u$ we write $\rho_u=|u|^2$ and $j_u=u^\dagger\alpha u$, with the three spatial matrices in the current. Let $W,J$ be the sums of densities and currents over this list. Then
\begin{equation}\label{eq:RSTP4} %
0\le W-v\cdot J\quad(|v|\le1),\qquad \sup_\gamma\int_{t_0}^T(W-\dot\gamma\cdot J)(t,\gamma(t))\,dt\le CN
\end{equation}
over all causal Lipschitz paths in space. To prove the bound, we use \eqref{eq:FRPA2}. Each translation contributes a real factor $\nu_i\partial_q$ and $Y$ contributes $(\nu_2/\epsilon)\partial_q$. Thus the radiation integrand of $p_{l,\alpha}$ is bounded by $C4^{-l}\sqrt N\chi(\nu)$, and its $\Pb$ part has the extra factor $1/M$. Indeed, the derivative weight and \eqref{eq:RSTP2} leave a factor at most $C_k(C/N^3)^l(1+l)^{2k}$. The same reasoning with one extra derivative gives polynomial bounds for $W$, $J$ and their first derivatives on spacetime.

The projections $\Pg,\Pb$ can be passed inside the real integral in \eqref{eq:FRPA2}. For a projected radiation vector, their outputs may have a component in $P_{-\nu}$, but it costs at most $C\epsilon$ times the original size by the commutators with $P_\nu$. For the $P_\nu$ component we use the single path bound \eqref{eq:FRPA5} before integrating in angle, with the $q$ support of fixed length. The other component costs at most the supremum bound times $C\epsilon\sqrt T$ before multiplying by $M$ on the smaller part. Since $M\epsilon\sqrt T\le1$, the square root of each path integral is at most $C2^{-l}\sqrt N$. This proves \eqref{eq:RSTP4}. Approximation by smooth timelike paths gives the same bound for the stated paths. Each $p_{l,\alpha}$ is also bounded in slice $L^2$ and in supremum by $CN^C4^{-l}$ by \eqref{eq:FRPA2}, since the compact $q$ integral vanishes and $\|\chi\|_2$ is polynomial. For its lower chirality these last bounds have the extra factor $\lambda$.

We define the future action from a point by
\[
\Phi(t,x)=\sup_{\gamma(t)=x}\int_t^T(W-\dot\gamma\cdot J)(s,\gamma(s))\,ds.
\]
We use paths in the whole space, since $p$ is given there. This function lies in $[0,CN]$ and is Lipschitz with polynomial bound. Indeed, we use translated paths for the spatial bound and restriction or constant extension for the time bound, using the bounds on $W,J$. At points of differentiability,
\begin{equation}\label{eq:RSTP5} %
(\partial_t+v\cdot\nabla)\Phi\le-(W-v\cdot J)\qquad(|v|\le1),
\end{equation}
by first following a segment of velocity $v$. This holds simultaneously for all $v$ by continuity in $v$. We put $\cD(Z)^2=W|Z|^2-J\cdot j_Z$.

\medskip
\noindent\textbf{Step 2. The weighted system.} We take a large fixed $C_1$ to be chosen below and define
\[
m_l=\exp(-C_1(l+1)\Phi/M),\qquad \theta_l=M/(l+1)\qquad(l<M).
\]
For $l<M$ we use the fields
\[
Z_{l,\alpha,g}=m_lw_{l,\alpha}\Pg\partial^\alpha Y^lz,\qquad Z_{l,\alpha,b}=m_l\theta_lw_{l,\alpha}\Pb\partial^\alpha Y^lz.
\]
At $l=M$ we use just $Z_{M,\alpha}=m_Mw_{M,\alpha}\partial^\alpha Y^Mz$ with the full Dirac operator. For lower orders the spatial matrix in direction two is omitted from the left side and placed on the right as a coupling to order $l+1$. The second current of each lower field is zero by the real splitting. Hence in the backwards charge identity the contribution from the exponential weight on every field, including the highest one, is a favorable term at least
\[
2C_1(l+1)\cD(Z)^2/M
\]
on the controlled side, by \eqref{eq:RSTP5}. All integrations by parts with these weights are valid for Lipschitz multipliers. We only differentiate the weight in this charge identity. The transverse terms without the weights use $\partial_2=\epsilon Y$. In the weighted equations their slice $L^2$ cost, summed in squares and then square rooted, is at most
\begin{equation}\label{eq:RSTP6} %
C\epsilon N^{10}\cE(t),\qquad \cE(t)^2=\sum_Z\int_{B_t}|Z|^2.
\end{equation}
Indeed, $w_{l,\alpha}/w_{l+1,\alpha}=N^4(l+1)^2$, the largest extra weight is $M$, and $m_l/m_{l+1}=\exp(C_1\Phi/M)\le2$ for large $N$ after fixing $C_1$. At $l=M-1$ one uses the orthogonal projection of the full last field. There is no transverse remainder at $l=M$.

\medskip
\noindent\textbf{Step 3. Absorption of the linearized terms.} In the absolute charge pairing of each field with the part of the cubic term linear in $z$, the sum is bounded pointwise by
\begin{equation}\label{eq:RSTP7} %
C'_h\sum_Z\frac{l+1}M\cD(Z)^2,
\end{equation}
where $C'_h$ may also depend on the fixed spatial order $k$. We give the details for the weighted products. We distribute the transverse derivatives as $l=i+j+r$ on $z,p,p$. The ratio of the derivative weight to the product of the three weights, after including the Leibniz coefficient in this variable, is $i!j!r!/l!\le1$. Spatial Leibniz constants are bounded in terms of $k$. Also $m_l/m_i\le1$. The four point inequality \eqref{eq:FRPA4} gives a sum of products of pairings of the output and input fields with one free factor each. For each pairing with a normalized free derivative we use the definition of $\cD$. This costs $2^{-j}$ or $2^{-r}$, with a further factor $M^{-1}$ for each $\Pb$ free factor.

At $l<M$, a $g$ output and $b$ input cost $1/\theta_i=(i+1)/M$ from the field weights. A $g$ output and $g$ input require one $b$ free factor. A $b$ output with $b$ input costs $\theta_l/\theta_i\le1$ and requires one $b$ free factor. A $b$ output and $g$ input require two $b$ free factors and cost at most $M$ from the field weights. This uses precisely the two projected cubic formulas above. Thus the total remaining coefficient in all these cases is at most $\sqrt{(i+1)(l+1)}/M$. For $l=M$ no projection of the top input is needed when $i=M$. For $i<M$ we use either input, bounding the cost by one. Since
\[
1\le\sqrt{1+l-i}\,\sqrt{(i+1)(l+1)}/M\qquad(l=M),
\]
the extra factor is at most $\sqrt{1+j+r}$. The kernel $(j,r)\mapsto2^{-j-r}\sqrt{1+j+r}$ is summable. The Cauchy--Schwarz inequality between input and output indices at each shift now gives \eqref{eq:RSTP7}. We choose $C_1$ larger than the fixed charge constant in this bound. The linear mass term acts skew symmetrically within each real component and has no cost.

\medskip
\noindent\textbf{Step 4. All other terms.} The error of the free wave as a solution, after the indicated differentiations and weights, costs at most $CN^C(|\mu|+\lambda)$ in the square sum of the slice source norms. For the mass this follows directly, and each pure free cubic contains a lower chiral factor. We use one slice $L^2$ bound and two supremum bounds from \eqref{eq:RSTP4} and its proof. The terms with at least two differences cost at most
\begin{equation}\label{eq:RSTP8} %
CN^C(\cE(t)^2+\cE(t)^3)
\end{equation}
in the same norm. To justify this point, for two or three errors with respective transverse orders $l_j$ the quotient $m_l/\prod_jm_{l_j}$ is at most $\exp(2C_1\Phi/M)\le2$ for large $N$. The ratios of the derivative weights are as above and the remaining component weights cost at most $M$. All sums have polynomial length. For a factor with at most $k-2$ ordinary derivatives one has
\[
\|m_lw_{l,\alpha}\partial^\alpha Y^lz(t)\|_{L^\infty(B_t)}\le CN^C\cE(t).
\]
Indeed, $\log m_l$ has polynomial Lipschitz constant. On balls of radius a sufficiently small fixed negative power of $N$ the weights are comparable to their value at the center. We use the ordinary local $H^2$ embedding on these balls, with at most two more ordinary derivatives at the same $l$. The constants are polynomial also at the boundary by rescaling smooth charts on $B_t$ for $t\ge t_0$. No derivatives of the Lipschitz weights are needed in this use of the embedding. At most one factor has more than $k-2$ ordinary derivatives. This proves \eqref{eq:RSTP8}.

\medskip
\noindent\textbf{Step 5. Conclusion.} We integrate backwards on $B_t$ and use \eqref{eq:RSTP6}--\eqref{eq:RSTP8}, absorbing \eqref{eq:RSTP7}. The boundary flux is nonnegative and, up to the conventional factor two, is the sum of $|P_{-\omega}Z|^2$. Hence, while $\cE\le N^{-B/2}$, the energy inequality has an integrated linear coefficient bounded by
\[
CT(\epsilon N^{10}+N^{C-B/2}).
\]
It is bounded uniformly for $B$ sufficiently large. Gronwall's inequality and the source bound give
\[
\sup_{[t_0,T]}\cE+\Big(\sum_Z\|P_{-\omega}Z\|^2_{L^2(\Gamma_0)}\Big)^{1/2}\le CN^Ce,
\]
including the initial component weight $M$. One can obtain this directly by using the inequality for the square root of the energy first and then returning to the squared identity for the flux. Here $\Gamma_0$ is the side of this truncated cone. This closes the assumed smallness for $B$ sufficiently large. At $l=0$, $m_0\ge1/2$, so we recover the ordinary derivative bounds and the projected flux in \eqref{eq:RSTP3}. For the flux we use the sum of the two split spinors and the triangle inequality. These bounds also ensure smooth continuation as in \eqref{eq:SCQB1} on each compact cone portion, since the ordinary second derivatives are included.

Finally, on the remaining cone up to $t_0$ the free wave vanishes by its radiation support. At $t_0$ the data are small in $H^k$ on the fixed ball. Extension from that ball and the usual small-data algebra estimate on a bounded time interval give the assertion through zero, including the flux by integration of the differentiated charge identities. This proves \eqref{eq:RSTP3}.
\end{proof}

\begin{remark}\label{rem:RSTP-limits}
The hypothesis at the top of the cone involves orders up to $M=N^2$ in the narrow direction. Smallness in a fixed Sobolev norm alone does not imply it. Nor does Proposition~\ref{prop:RSTP3} describe the transmission from much larger radii down to this top. Both matters need to be addressed before this estimate can be used in an infinite construction; this is done in Sections~\ref{sec:gevrey}--\ref{sec:far}.
\end{remark}
\section{All translation orders in the almost real regime}\label{sec:gevrey}
%

We give a version of \eqref{eq:RSTP3} with a Gevrey bound in every direction. No regularity in angle is added to the radiation assumptions. The price in the spatial Gevrey radius is a fixed factor. The additional time radius, if recovered from spatial data, is an inverse power of $N$.

We keep the setup of \eqref{eq:RSTP1}--\eqref{eq:RSTP2}, with \eqref{eq:RSTP2} at all orders. We fix $P\ge4$, and allow $M\le H\le\infty$. For $\gamma=(l,\alpha,b)$ we write
\begin{equation}\label{eq:RGEV1} 
\begin{aligned}
D_\gamma&=Y^l\partial_x^\alpha\partial_t^b,&\qquad n&=|\gamma|=l+|\alpha|+b,\qquad 0\le l\le H,\\
w_\gamma&=\frac{N^{-4l-P|\alpha|-Qb}}{(n!)^2},&\qquad \bar w_\gamma&=2^{-n}w_\gamma.
\end{aligned}
\end{equation}
Here $Q\ge P$ is a sufficiently large fixed constant. One can use an additional cutoff $n\le L$ for any $L\ge M$, including $L=\infty$. For finite $L$, radiation bounds only through order $L+1$ are needed. We denote the resulting index set by $\cI$. The time coordinate in $\gamma$ refers to ordinary derivatives before restriction, including at the top of the cone. We denote the lateral boundary with measure $t^2\,dt\,d\omega$ by $\Gamma$.

\begin{proposition}\label{prop:RGEV2} %
There are constants $Q,A,B$ depending only on $P,D,E,C_0,h$ such that the following holds for the smooth top data of Proposition~\ref{prop:RSTP3}, with $z=v-p$. If
\[
e=|\mu|+\lambda+\Big(\sum_{\gamma\in\cI,\ b=0}w_\gamma^2\|D_\gamma z(T)\|^2_{L^2(B_T)}\Big)^{1/2}\le N^{-B},
\]
then, in addition to existence down to zero, one has
\begin{equation}\label{eq:RGEV2} %
\sup_{0<t\le T}\Big(\sum_{\gamma\in\cI}\bar w_\gamma^2\|D_\gamma z(t)\|^2_{L^2(B_t)}\Big)^{1/2}+\Big(\sum_{\gamma\in\cI}\bar w_\gamma^2\|P_{-\omega}D_\gamma z\|^2_{L^2(\Gamma)}\Big)^{1/2}\le N^Ae.
\end{equation}
If the assumption at $T$ includes all the time derivatives with the indicated weights, we remove the restriction $b=0$ from the definition of $e$ above, and use that larger $e$ also in \eqref{eq:RGEV2}. Then any fixed $Q\ge P$ suffices, with constants allowed to depend on it. All these assertions are uniform in $L,H$.
\end{proposition}

\begin{proof}
We take $L<\infty$ first. The estimates below will be uniform for the finite sums, so monotone convergence gives the result also with no truncation. We use $CN^C$ for polynomial costs, displaying separately any dependence on the derivative order.

\medskip
\noindent\textbf{Step 1. Leibniz coefficients.} In a differentiated triple product indexed by $\gamma=\xi+\eta+\zeta$ we put $i=|\xi|$, $j=|\eta|$, $r=|\zeta|$. The absolute scalar coefficient when all derivatives are normalized by their weights is bounded by
\begin{equation}\label{eq:RGEV3} %
\binom{\gamma}{\xi,\eta,\zeta}\frac{w_\gamma}{w_\xi w_\eta w_\zeta}\le\binom{n}{i,j,r}^{-1}.
\end{equation}
The same holds with $\bar w$. With $i$ a largest order, the last quantity is at most $2^{-j-r}$ by the two binomials $\binom{i+j}{j}$ and $\binom{i+j+r}{r}$. Consequently, in a square sum of source norms it suffices to put a largest factor in $\ell^2_\xi L^2_x$ and the other two in $\ell^1L^\infty_x$ with factors $2^{-j}$ and $2^{-r}$. Indeed, we extend nonnegative arrays by zero and use the triangle inequality in $\ell^2$ for translated input arrays. Any fixed polynomial in $j,r$ on the two smaller factors is harmless, since at order $j$ there are at most $(1+j)^5$ indices. There are only three choices for a largest factor.

\medskip
\noindent\textbf{Step 2. Time jets at the top.} We write $E_d$ for the square sum norm of $w_\gamma D_\gamma z(T)$ in $L^2(B_T)$ over $b\le d$. If $j\le L/2$, then at the same time order and transverse index one may borrow up to two extra spatial translations to estimate the corresponding supremum. Their weight ratios are bounded by $CN^{2P}(1+j)^4$. The ordinary $H^2$ embedding on unit balls or boundary charts of $B_T$ gives the same upper bound times $E_d$ for the weighted supremum. At this step none of these costs depends on $Q$. The free fields $w_\gamma D_\gamma p$ enjoy both supremum and $L^2$ bounds $CN^C4^{-n}$, with an extra factor $\lambda$ for their lower chirality. In the proof of \eqref{eq:RSTP4} each temporal derivative brings $-\partial_q$ and the normalized radiation bound gains $(C/N^3)^n$.

For $b\ge1$ we express one time derivative by
\[
\partial_tz=-\alpha\cdot\nabla z-i\beta(\mu+hS_{p+z})(p+z).
\]
The first term trades one time derivative for a spatial one at cost $N^{P-Q}$. The remaining terms have an extra weight ratio $N^{-Q}/n^2$ over \eqref{eq:RGEV3}, now applied at total order $n-1$. Every resulting factor has time order at most $d-1$ when $b\le d$. In the pure free cubic we use the small opposite chirality. Hence for $d\ge1$
\[
E_d\le E_0+CN^{C-Q}(E_{d-1}+E_{d-1}^2+E_{d-1}^3+|\mu|+\lambda),
\]
where $C$ is independent of $d$ and $Q$. Here and below the smallness assumption includes $|\mu|\le1$. Taking $Q$ large gives $E_L\le2e$ by induction. If time jets are already assumed, we omit this step.

\medskip
\noindent\textbf{Step 3. Weighted charge.} On $t_0\le t\le T$ we repeat \eqref{eq:RSTP4}--\eqref{eq:RSTP5} with the free fields $2^n\Pg w_\gamma D_\gamma p$ and $2^nM\Pb w_\gamma D_\gamma p$. The single path norm of each is at most $C2^{-n}\sqrt N$ by the same projection argument. More explicitly, for a radiation vector $a=P_\nu a$ and either real projection $R=\Pg,\Pb$,
\[
\begin{aligned}
P_{-\nu}Ra&=[R,P_\nu]a=(\nu_2/2)[R,\alpha_2]a,\\
|(I-\alpha\cdot v)^{1/2}Ra|&\le(1-v\cdot\nu)^{1/2}|Ra|+C|\nu_2|\,|a|\qquad(|v|\le1).
\end{aligned}
\]
The second line uses compression to $P_\nu$ for the first summand. On a causal path we put $v=\dot\gamma(t)$ and $q(t)=\gamma(t)\cdot\nu-t$. For the fixed support interval $K$, $\int\one_K(q(t))(1-v\cdot\nu)\,dt\le|K|$ by monotonicity, also for null paths. The second summand, even after multiplication by $M$, costs at most $CM\epsilon\sqrt T$ times the unprojected supremum at each angle in the path $L^2$ norm. Thus no preservation of the second component of the current under real projection is needed. For one additional translation, the majorant on radiation gains at most $CN(1+n)^2$ over the bound with factor $4^{-n}$. Thus all costs for $W$, $J$ and their first derivatives are polynomial, uniformly in $L$, and $0\le\Phi\le CN$. We set
\[
m_n=\exp(-C_1(n+1)\Phi/M),\qquad \theta_n=M/(n+1)\qquad(n<M).
\]
For $n<M$ we use the two weighted fields $m_nw_\gamma\Pg D_\gamma z$ and $m_n\theta_nw_\gamma\Pb D_\gamma z$, and for $n\ge M$ we keep the single full field $m_nw_\gamma D_\gamma z$. We write $\cE$ for the square sum norm in $L^2(B_t)$ of these fields. As $H,L\ge M$, every split order has access to the derivative with $l$ increased by one. In \eqref{eq:RSTP6} the weight ratio for this step is $N^4(n+1)^2$, so the same bound $C\epsilon N^{10}\cE$ holds.

The charge gain is $2C_1(n+1)\cD(Z)^2/M$ for each weighted field $Z$. For a cubic term linear in $z$ with error order $i$, the four cases in the proof of \eqref{eq:RSTP7} apply for $n<M$ with $l$ replaced by $n$. At $n\ge M$ one uses full spinors, expanding the free factors into their two real parts. The input weight costs at most one, also when the input has been split. For $i\ge M$ one already has $1\le\sqrt{(n+1)(i+1)}/M$. If $i<M\le n$, we use
\[
1\le\sqrt{1+n-i}\,\sqrt{(n+1)(i+1)}/M,
\]
since $(1+n-i)(1+i)\ge1+n$. Also $m_n/m_i\le1$. The gain $2^{-j-r}$ from the list of free fields makes the additional factor $\sqrt{1+j+r}$ summable over the two free multi-indices. For each of these shifts, the Cauchy--Schwarz inequality in the error index proves \eqref{eq:RSTP7} with $n$ in place of $l$, with a constant independent of $L$. We take $C_1$ fixed and large enough to absorb this bound.

\medskip
\noindent\textbf{Step 4. Higher products.} For an error of order $j\le L/2$ one has
\begin{equation}\label{eq:RGEV4} %
\|m_jw_\eta D_\eta z(t)\|_{L^\infty(B_t)}\le CN^C(1+j)^C\cE(t).
\end{equation}
In fact, $\log m_j$ has spatial Lipschitz constant at most $CN^C(1+j)$. On balls of radius $cN^{-C'}(1+j)^{-1}$, with a fixed $C'$ large enough, the weight is comparable to its value at the center. We use the $H^2$ embedding after rescaling, as in \eqref{eq:RSTP8}. Two more spatial translations cost at most $CN^{2P}(1+j)^4$, and the ratio $m_j/m_{j+2}$ is at most two. The estimate follows, including on the boundary of $B_t$ for $t\ge t_0$. For the remaining error, if it has a largest order, we use only its $L^2$ norm. The quotient of the exponential weight of the output by the product over error inputs is at most $\exp(2C_1\Phi/M)\le2$. Thus \eqref{eq:RGEV3}--\eqref{eq:RGEV4} prove \eqref{eq:RSTP8} uniformly in $L$. The free defect costs $CN^C(|\mu|+\lambda)$ in the square sum, by the same calculation as at the top.

The backward charge estimate and the continuity argument after \eqref{eq:RSTP8} now give the weighted energy and flux bound $CN^Ce$ on this part of the cone, with constants independent of $L$. For large enough $N$ one has $2^{-n}\le2m_n$ at every order, because $C_1\Phi/M\le C/N$. Thus these bounds give precisely \eqref{eq:RGEV2} down to $t_0$. In particular, the spatial $H^5$ norm of $z(t_0)$ on the fixed ball is small. The same continuation by a small $H^5$ extension as in Proposition~\ref{prop:RSTP3} suffices for existence on the remaining cone. Higher order estimates there can be obtained inside the cone, without extending in the Gevrey norm.

\medskip
\noindent\textbf{Step 5. Near the vertex.} Here $p=0$ and we use $\bar w$ directly with full spinors throughout. We put
\[
F(t)=\sup_{t\le s\le t_0}\Big(\sum_{\gamma\in\cI}\|\bar w_\gamma D_\gamma z(s)\|^2_{L^2(B_s)}\Big)^{1/2}.
\]
For $j\le L/2$ and $t\le s\le t_0$,
\begin{equation}\label{eq:RGEV5} %
\|\bar w_\eta D_\eta z(s)\|_{L^\infty(B_s)}\le CN^C(1+j)^CF(t).
\end{equation}
Indeed, we fix $x\in B_s$ and use Taylor's formula in time from $t_0$ with integral remainder involving $\partial_t^2$. For $\tau\in[s,t_0]$, the scaled Sobolev inequality on $B_\tau$ bounds this second time derivative at $x$ by $CN^C(1+j)^C\tau^{-3/2}F(t)$, including the original weight. Only two extra time and two extra space translations are used, and $j+4\le L$. The terms at $t_0$ have the fixed-ball bounds, and the integral of $(\tau-s)\tau^{-3/2}$ is uniformly bounded. This proves \eqref{eq:RGEV5}.

By \eqref{eq:RGEV3}, the weighted cubic source at time $s$ thus costs at most $CN^CF(s)^3$ in the square sum. The mass again costs nothing. The unweighted charge identity for these constant multiples of the derivatives gives
\[
F(t)\le F(t_0)+CN^C\int_t^{t_0}F(s)^3\,ds.
\]
Taking $B$ sufficiently large keeps $F(t)\le2F(t_0)$, and the same squared identity bounds the flux. This finishes the proof of \eqref{eq:RGEV2}. The argument takes place on truncated cones with positive lower time, with estimates uniform as this time tends to zero.
\end{proof}

\begin{remark}\label{rem:RGEV-separate}
The estimate at any fixed order $n$ gives a cost polynomial in $N$. For separate factorials one can replace $\bar w_\gamma$ on the left of \eqref{eq:RGEV2} by
\[
18^{-n}\frac{N^{-4l-P|\alpha|-Qb}}{(l!\,|\alpha|!\,b!)^2},
\]
since the multinomial coefficient is at most $3^n$. On the right the separate factorials give a stronger hypothesis. Reducing the output radii by another factor two also gives a sum of the norms at each time and a sum of the flux norms, by the Cauchy--Schwarz inequality. The transverse cutoff may be exactly $H=N^2$ even when the ordinary translations have no cutoff.
\end{remark}
\section{Propagation from a distant face to the two-beam interaction}\label{sec:far}
%

We give a comparison for the large-time portion of one normalized cone. Its constants are independent of the distance to the top face. The background at the preceding scales is subtracted before estimating the error. A small second chirality in the new free pulse costs only a polynomial in the large parameter.

\subsection{Assumptions and norms}

We take $m=6$, or any fixed $m\ge6$, and
\[
T=N^D,\qquad D>10,\qquad R\ge T,\qquad \gamma=N^{-4},\qquad \epsilon=N^{-E},\qquad E>D+14.
\]
We use the simultaneous rotations, boosts and scaling $V$ of \eqref{eq:SLG4}, and $Y=\epsilon^{-1}\partial_2$. All constants and unspecified polynomial bounds may depend on the fixed exponents, $m$, $h$ and the fixed profile bounds, and are independent of $N,R,L$.

Let $p$ be a free massless wave of radiation $f(q,\nu)$ as in \eqref{eq:FRPA2}, with $P_\nu f=f$ and $\int f\,dq=0$, supported in $-C_0\le q\le-1/C_0$ and in two disks of the following form. We write
\[
\nu=(\sqrt{1-v^2}\cos\theta,\ v,\ \sqrt{1-v^2}\sin\theta),\qquad d\nu=dv\,d\theta.
\]
We require $|v|\le C_0\epsilon$ and $|\theta-\theta_*|\le C_0\gamma$ about $\theta_*=0,\pi$. We denote by $f_-$ one fixed smaller Weyl component. Suppose $0\le\lambda\le1$ and, for $0\le a\le m$, $j\ge0$,
\begin{equation}\label{eq:FAR1} %
|\nabla_\nu^a\partial_q^jf|+\lambda^{-1}|\nabla_\nu^a\partial_q^jf_-|\le C_0\sqrt N\,N^{P_0a}(C_0N)^j(j!)^2\chi(\nu),
\end{equation}
where $\chi$ is the indicator of the two disks divided by $\epsilon\gamma$, $P_0$ is fixed, and for $\lambda=0$ the smaller component vanishes and its term is omitted. One may take ordinary angular derivatives in the indicated charts. Polynomial losses per fixed angular derivative are allowed.

For $I=(\alpha,A,l,\beta)$ we let $|\alpha|+|A|\le m$, $0\le l\le L$ for $N^2\le L\le\infty$, and $\beta\in\mathbb N^4$. Here $\alpha$ is a spatial multi-index, $\beta$ includes time, and $A$ is a word in the simultaneous fields. For any fixed $C_*\ge4$ and sufficiently large fixed $P$ we put
\begin{equation}\label{eq:FAR2} %
\begin{aligned}
j_I&=l+|\beta|,\qquad D_I=\partial_x^\alpha Y^lV^A\partial^\beta,\qquad w_I=\frac{N^{-|\alpha|-P|A|-4l-C_*|\beta|}}{(j_I!)^2},\\
Z_I(f)&=w_ID_If.
\end{aligned}
\end{equation}
The unrestricted translations act first. This avoids an order-dependent commutator when two additional rotations are used to bound an error in supremum. On the cone $T\le t\le R$, $r=|x|\le t$, we set
\[
\cF_-(y)^2=\|y(R)\|^2_{L^2(B_R)}+\iint_{r\le t}\big|\partial_t|y|^2+\operatorname{div}(y^\dagger\alpha y)\big|.
\]
We use the subscript here for the backwards charge cost, independently of chirality. A shorter interval ending at $R$ is permitted. The controlled quantities include each slice $L^2$ norm and the square root of twice the integrated squared $P_{-\omega}$ trace on the side of the cone.

\begin{proposition}\label{prop:FAR4} %
Let $u$ be a smooth solution of $Lu=-i\beta(\mu+hS_u)u$ on this cone. Let $u+p+z$ solve the same equation from smooth top data, with $z(R)$ supported in $R-C_0\le r\le R$ inside the ball. Put
\begin{equation}\label{eq:FAR3} %
\begin{aligned}
b_0&=\Big(\sum_I\sup_{T\le t\le R}\|Z_I(u)(t)\|^2_{L^\infty(t-C_0\le r\le t)}\Big)^{1/2},\\
e_0&=\Big(\sum_I\|Z_I(z)(R)\|^2_{L^2(B_R)}\Big)^{1/2},\qquad e=e_0+\lambda+|\mu|R+b_0\sqrt R.
\end{aligned}
\end{equation}
The differentiated top data are computed from the equations. There are fixed $A_0,B_0>0$ such that for large $N$ and $e\le N^{-B_0}$, the solution exists smoothly down to $T$ on the cone and
\begin{equation}\label{eq:FAR4} %
\Big(\sum_I\cF_-(Z_I(z))^2\Big)^{1/2}\le N^{A_0}e.
\end{equation}
In particular at $T$ this supplies the jointly weighted $L^2$ array with $A$ empty. For the full perturbation $u+z$ there one adds at most $CT^{3/2}$ times the same supremum cost of $u$ on $B_T$ at that slice.
\end{proposition}

\subsection{Path norms on the long tail}

\begin{lemma}\label{lem:FAR5}
For $N$ sufficiently large,
\begin{equation}\label{eq:FAR5} %
\Big(\sum_IX_{[T,R]}(Z_I(p))^2\Big)^{1/2}\le C\Big(\frac N{\gamma\sqrt T}\Big)^{1/2}=o(1).
\end{equation}
These are whole space path norms, including paths outside the cone. We also have
\begin{equation}\label{eq:FAR6} %
\begin{aligned}
\Big(\sum_I\sup_t\|Z_I(p)(t)\|_2^2\Big)^{1/2}&\le CN^C,\\
\Big(\sum_I\|Z_I(p)(t)\|_\infty^2\Big)^{1/2}&\le C\sqrt N\min\{1,(\gamma\sqrt t)^{-1},(\epsilon\gamma t)^{-1}\}=:P(t).
\end{aligned}
\end{equation}
The same three estimates for the smaller chirality have an extra factor $\lambda$. In particular $\int_T^RP^2\le CN^C$, $\int_T^RP\le CN^C\sqrt R$, and $\int_T^RP(t)/t\,dt\le CN^C$, independently of the length of the interval in the first and third bounds.
\end{lemma}

\begin{proof}
Indeed $Z_I(p)$ is free and its radiation $g_I$ remains projected. By \eqref{eq:FSTA3} the translations contribute $N_\nu\partial_q$ with $N_\nu=(-1,\nu)$ here, and $Y$ contributes $(\nu_2/\epsilon)\partial_q$. Acting on the profile with $V^A$ contributes at most $|A|$ additional angular or $q$ derivatives and fixed smooth coefficients on the support. Differentiating the translation multipliers on the right of $V^A$ costs at most $C_m(1+|\beta|)^m$. The factorial quotient from the additional fixed derivatives is bounded by $C_m(1+j_I)^{2m}$, using $|\alpha|+|A|\le m$. We take $P\ge P_0+3$. Thus by \eqref{eq:FAR1} and the power $N^{-4j_I}$ in \eqref{eq:FAR2} one has
\[
|g_I(q,\nu)|\le C\sqrt N\,4^{-j_I}\chi(\nu),
\]
with the additional factor $\lambda$ on the smaller component, since all operators preserve chirality. The support and the zero integral in $q$ are preserved. The compact primitive and \eqref{eq:FRPA2} give the first bound of \eqref{eq:FAR6}.

For each $t\ge T$ and $x\in\R^3$, the $\chi$ mass of directions where $x\cdot\nu-t$ lies in the indicated support is at most
\begin{equation}\label{eq:FAR7} %
C\min\{1,(\gamma\sqrt t)^{-1},(\epsilon\gamma t)^{-1}\}.
\end{equation}
The last bound follows by full latitude integration, since $|x|\ge t-C_0$ on a nonempty set. For the middle bound, if $|x_2|C_0\epsilon\ge t/4$, we use $\partial_v(x\cdot\nu)=(x_2-vx\cdot\nu)/(1-v^2)$, whose modulus on the set is at least $ct/\epsilon$. For fixed $\theta$ the function has at most two monotonicity intervals, so this costs $C/t$ after normalization. Otherwise, at fixed $v$ the second $\theta$ derivative has modulus $|x\cdot\nu-vx_2|\ge t/2$ on the set. The total length is at most $C/\sqrt t$, by splitting the sinusoid into its bounded number of monotone pieces and using the second derivative bound on each preimage interval. This proves \eqref{eq:FAR7}, and hence the second bound of \eqref{eq:FAR6}.

For any timelike path $x(t)$, we integrate \eqref{eq:FRPA2} against $(I-\alpha\cdot\dot x(t))^{1/2}$. The norm of this matrix on the projected integrand is $(1-\nu\cdot\dot x(t))^{1/2}$. We apply the Cauchy--Schwarz inequality with the active mass \eqref{eq:FAR7} as the first squared factor. In the second factor we integrate in $t$ at fixed $\nu$, using $q=x(t)\cdot\nu-t$ and its Jacobian $1-\nu\cdot\dot x(t)$. Thus
\[
X_{[T,R]}(Z_I(p))^2\le CN16^{-j_I}/(\gamma\sqrt T).
\]
There are at most $C_m(1+j)^4$ indices at level $j$. Summation proves \eqref{eq:FAR5}.
\end{proof}

\subsection{Backwards charge and summation}

\begin{lemma}\label{lem:FAR8}
For the pairing $d$ of \eqref{eq:FRPA3} one has
\begin{equation}\label{eq:FAR8} %
\|d(y,f)\|_{L^2(r\le t)}\le\cF_-(y)X_{[T,R]}(f)
\end{equation}
for smooth fields with $f$ defined globally.
\end{lemma}

\begin{proof}
To see this for the fields used here, let $\Phi(t,x)$ be the supremum of the path action of $f$ from $T$ up to $(t,x)$. Thus $0\le\Phi\le X(f)^2$. It is locally Lipschitz by translating and restricting paths and by constant extension, since the fields are smooth on the compact regions reached by the paths. At points of differentiability $(\partial_t+v\cdot\nabla)\Phi\ge|f|^2-v\cdot j(f)$ for all $|v|\le1$, by appending short segments. We apply the divergence theorem to the charge current of $y$ times $\Phi$, using the velocity $j(y)/|y|^2$ where $y\neq0$. The outward boundary term at $r=t$ is nonpositive and the bottom weight vanishes. This proves \eqref{eq:FAR8}. Piecewise linear causal paths in this argument can be approximated by smooth timelike paths.
\end{proof}

We detail the uniform summation of products. A weighted cubic term at index $I$ with input indices $I_1,I_2,I_3$ has coefficient at most
\begin{equation}\label{eq:FAR9} %
C_m\binom{j_I}{j_{I_1},j_{I_2},j_{I_3}}^{-1}
\end{equation}
after factoring out the three input weights. Indeed, the product of the translation multinomial coefficients is at most the multinomial for the total count $j_I$, and the factorials supply its inverse square. The simultaneous fields distribute by the covariant product rule of \eqref{eq:SLCQ5}. There are only boundedly many distributions of the fixed orders. The trilinear convolution with \eqref{eq:FAR9} maps three $\ell^2$ sequences to $\ell^2$ uniformly in any truncation $j_I\le J$. We order the three counts as $j_1\ge j_2\ge j_3$. The multinomial is at least $2^{j_2+j_3}$, by factoring off the smallest count, then the middle one. Thus one may use Young's inequality in the five indices $(l,\beta)$ with the largest factor in $\ell^2$ and each smaller one in $\ell^1$ after multiplying by $2^{-j}$. The Cauchy--Schwarz inequality gives the stated bound. The restrictions on $l$ and the total count only delete nonnegative terms in this majorant.

\begin{lemma}\label{lem:FAR10}
For indices with $|\alpha|+|A|\le m-3$, the shell support gives
\begin{equation}\label{eq:FAR10} %
\Big(\sum_{I\text{ of these orders}}\|Z_I(z)(t)\|_\infty^2\Big)^{1/2}\le CN^Ct^{-1}\mathfrak E,\qquad \mathfrak E=\Big(\sum_I\cF_-(Z_I(z))^2\Big)^{1/2}.
\end{equation}
Here and in the proof one may use the truncation $j_I\le J$.
\end{lemma}

\begin{proof}
In fact $p$ vanishes in $r<t-C_0$ by \eqref{eq:FRPA2}, and finite speed of propagation gives the same vanishing for $z$ by the top assumption. We integrate a radial derivative from that interior, using $r\asymp t$ on this shell of fixed width, and take two spatial spin rotations for the Sobolev inequality on the sphere. Commuting these rotations past $\partial_x^\alpha Y^l$ only gives ordinary spatial translations in place of translations, and possibly replaces one or two $Y$ factors by $\epsilon^{-1}$ times spatial translations. The resulting indices use at most three more fixed orders and the same or a smaller $j_I$. When $q=1,2$ factors $Y$ are replaced, the extra coefficients cost at most $C(1+l)^q\epsilon^{-q}$ and the weight ratio includes $((j_I-q)!/j_I!)^2$. Thus the total loss is bounded by a fixed power of $N$ independently of $l$ and $j_I$. The rightmost $\partial^\beta$ is never commuted. Each index has boundedly many neighbors in these estimates. This proves \eqref{eq:FAR10} without a loss of radius at high orders.
\end{proof}

\begin{proof}[Proof of Proposition~\ref{prop:FAR4}]
We use $Z_I=Z_I(z)$ and suppose the solution is smooth on a subinterval ending at $R$. We commute the equation for the difference, distributing the derivatives on the cubic term as in \eqref{eq:FAR9}. The mass on $Z_I$ itself has zero charge pairing. Extra scaling commutations on the mass involve only shorter words. For the terms with one $z$ and two $p$ we use the four point inequality in \eqref{eq:FRPA4} on the charge pairing. It suffices to pair the test $Z_I$ with one free derivative and the input error with the other. By \eqref{eq:FAR8} and the Cauchy--Schwarz inequality in spacetime this costs, per normalized product,
\[
C_h\cF_-(Z_I)\,\cF_-(Z_{I_1})X(Z_{I_2}(p))X(Z_{I_3}(p)).
\]
Here $Z_{I_j}(p)$ denotes the weighted derivative of the free field. We divide by the output charge cost after taking its squared identity with absolute defect, using $x^2\le a^2+xy\Rightarrow x\le a+y$ for nonnegative quantities. The other source terms may be estimated in $L^1_tL^2_x$, since the slice norm is bounded by the charge cost. Summing by \eqref{eq:FAR9}, the entire linear contribution with two free factors costs at most $C_hN(\gamma\sqrt T)^{-1}\mathfrak E$, which can be absorbed by \eqref{eq:FAR5}.

We give the remaining source bounds in the array square sum, with $N^C$ allowed to change a fixed number of times. The pure free cubic has at least one smaller chirality in each nonzero product. We use one $L^2$ bound and two suprema of \eqref{eq:FAR6} after removing $\lambda$ from that factor. It costs $CN^C\lambda$ by the integrated square bound. The bare mass on $p$ and the additional mass commutations cost $CN^C|\mu|R(1+\mathfrak E)$. Products with one background $u$ and two $p$ cost $CN^Cb_0\sqrt R$ by the integral of $P(t)$, and those with two backgrounds and one $p$ cost $CN^Cb_0^2R$. Only background values on the shell are used. The analogous linear terms in the error cost at most $CN^C(b_0\sqrt R+b_0^2R)\mathfrak E$, by putting that error in slice $L^2$.

In a product with two or three errors we put one of them in $L^2$ and the remaining errors in supremum. At most one of the errors can have fixed order above $m-3$, since $m\ge6$. Thus \eqref{eq:FAR10} gives an integral bound
\[
CN^C\big((1+b_0\sqrt R)\mathfrak E^2+\mathfrak E^3\big)
\]
by the integral of $P(t)/t$ or $t^{-2}$, and $\int_T^Rb_0/t\,dt\le b_0\sqrt R$ for large $T$. The summation in each case is precisely \eqref{eq:FAR9}. No power of $R$ multiplies a pure error term.

It follows for each finite truncation that $\mathfrak E\le CN^C(e+e\mathfrak E+\mathfrak E^2+\mathfrak E^3)$ when $e\le1$. Continuity of the running charge cost for the finite system and a sufficiently large fixed $B_0$ give \eqref{eq:FAR4}, uniformly in the truncation. Already the fixed spatial derivatives control $H^2$ for continuation on this compact cone as in \eqref{eq:SCQB1}. Taking the increasing limit proves the full estimate. This also gives the assertion at $T$ by the triangle inequality.
\end{proof}

\subsection{The order of the incident derivatives}

For use in \eqref{eq:FAR3} one may instead provide the top data with all translations to the left of the simultaneous fields, weighted by $N^{-3p}/(p!)^2$, where $p$ counts the total number of ordinary and $Y$ translations, including the fixed spatial ones. In this assumption we keep the same range $l\le L$ and all ordinary translation orders. Indeed, commuting $\partial^\beta$ through the bounded number of simultaneous fields gives at most $C_m(1+|\beta|)^m$ terms counted with coefficients, with unchanged ordinary translation count, since each commutator is a constant linear combination of translations. Each resulting index has boundedly many possible original neighbors up to these polynomial multiplicities. The factorial quotient costs at most $C_m(1+j_I)^{2m}$, and the weight change supplies $N^{-j_I+2m}$. Hence only a polynomial factor is needed in the square sum. This also applies to the background supremum bound and to analogous top data on the support.
\section{Transmission through the preceding solution with a sharp ray cost}\label{sec:transmission}
%

This estimate uses one physical frame up to the face where a new pair of beams is to be studied. The constants at high orders of translation must be controlled even though the low-order constants may be very large. No iteration of a large fixed loss on a sequence of dyadic intervals is needed.

\subsection{Parameters and directions of differentiation}

We use a large parameter $M$ and put
\begin{equation}\label{eq:SBM1} %
L_0=\sqrt M,\qquad a=\exp(-(1+o(1))L_0),\qquad R=\exp(L_0/6),\qquad P=\exp(M^{1/3}).
\end{equation}
A bound denoted $P^C$ allows any fixed power independent of $M$ and of truncations in the derivative order. Only finitely many choices of such powers are made. We fix $k\ge8$. Let $D_1,\dots,D_J$ be a fixed number of constant spacetime derivatives of the form $D_j=a\,v_j^\mu\partial_\mu$, where all entries of $v_j$ and those of a right inverse for the spanning map are bounded by $P^C$. In other words, $a\partial_\mu$ is a linear combination of the $D_j$ at this cost. An index $I$ denotes an ordered word in these translations, and $p=|I|$. We use all words with Euclidean summation or the sum of their norms as specified below. We write $V$ for the simultaneous operators of \eqref{eq:SLG4}, $N=(-1,\omega)$ and $D^\circ_j=(v_j^\mu N_\mu)\partial_q$. For $w$ and a projected amplitude $B$ with $q=(r-t)/a$, we form
\begin{equation}\label{eq:SBM2} %
\begin{aligned}
W_{\mu,I,A}&=\partial_\mu V^AD^Iw,\\
H_{\mu,I,A}&=\frac{N_\mu}{r\sqrt a}\partial_q\widehat V^A(D^\circ)^IB,\qquad E_{\mu,I,A}=W_{\mu,I,A}-H_{\mu,I,A}\qquad(|A|\le k).
\end{aligned}
\end{equation}
The induced operators are those in \eqref{eq:SLG5}. Only the coefficients of $D^\circ$ can be large at each translation; we will use their actual values on the source disks.

Let $u$ be a smooth solution on the cone up to time two to \eqref{eq:FSTA1}, with $\zeta$ a fixed Gevrey function of order two, constant on the two indicated sides. For the present estimate we assume
\begin{equation}\label{eq:SBM3} %
\sup_{0\le t\le2,\ r\le t}|\partial^pu|\le P^{C(p+1)}(p!)^2,\qquad p\ge0.
\end{equation}
Here $\partial^p$ denotes any word of spacetime derivatives. Let $F$ denote the right hand side of \eqref{eq:FSTA1} and $G=F'_u(t,u)$. We use a nonnegative rate $\Gamma'$ and an additional nonnegative function $b(t)$, with $\Gamma(0)=0$ and $\int_0^2b\le C\log P$. We write $\Theta(t)=\Gamma(t)+\int_0^tb$. We require on the angular region of the new wave in the cone, including its radiation support,
\begin{equation}\label{eq:SBM4} %
|h|\,\zeta(t)|P_{-\omega}u(t,t\omega)|^2\le\Gamma'(t)+b(t).
\end{equation}
It suffices to take a neighborhood of the radiation support of radius $C\sqrt{a/t}$ for $t\ge t_0$, with $t_0\ge aR/P^C$. Indeed, a difference generated by a free pulse at time two with transverse support $-C_0\le q\le0$ vanishes unless
\begin{equation}\label{eq:SBM5} %
t-C_0a\le r\le t,\qquad |x/r-\nu|\le C\sqrt{a/t}\quad\text{for some source direction }\nu.
\end{equation}
This follows from $x\cdot\nu\ge t-C_0a$ as in \eqref{eq:SMC7}. It uses the support of the full radiation, not a spatial localization of the leading array.

We take a smooth $B$, compactly supported in $-C_0\le q\le0$, satisfying \eqref{eq:SLCQ2} on this region and extended by zero in angle off the source disks. We assume the following amplitude bound. For $|A|\le k+1$ and $0\le j\le3$, the sum over $I$ of the suprema
\begin{equation}\label{eq:SBM6} %
\frac{2^p}{(p!)^2}e^{\Theta(t)}\big|\partial_q^j\widehat V^A(D^\circ)^IB\big|
\end{equation}
is bounded by $P^C$, also with one ordinary angular derivative on the entire expression inside the absolute values for $|A|\le k$. We may replace $2$ here by any larger fixed constant when needed. These bounds include the time and angular derivatives of order one needed on the principal array, since scaling generates $t\partial_t$ up to the other displayed terms. In checking this condition below we allow an arbitrary fixed number of additional $q$ derivatives.

\begin{proposition}\label{prop:SBM8} %
Suppose $u+w$ is prescribed at $t=2$ by adding the free wave with radiation $\partial_qB(2,q,\omega)$ at scale $a$, and the initial estimates are
\begin{equation}\label{eq:SBM7} %
\sum_{I,A,\mu}\frac{e^{\Theta(2)}}{(p!)^2}\|E_{\mu,I,A}(2)\|_{L^2(B_2)}\le P^C\sqrt a.
\end{equation}
For sufficiently large $M$ the solution is smooth in the cone down to $t_0$. With $t_0\ge aR/P^C$, the errors obey
\begin{equation}\label{eq:SBM8} %
\sup_{t_0\le t\le2}\Big(\sum_{\mu,I,A}\frac{e^{2\Theta(t)}}{(p!)^4}\|E_{\mu,I,A}(t)\|^2_{L^2(B_t)}\Big)^{1/2}\le P^C\sqrt{a/t_0}.
\end{equation}
The same bound holds on the part in this slab of each affine spacelike graph with inverse slope margin at most $P^C$, using $dX$ in the physical graph coordinates. In particular, the right side is $\exp(-L_0/12+o(L_0))$ or smaller. One may take any larger lower endpoint and obtain the corresponding bound.
\end{proposition}

\begin{proof}
We temporarily truncate at any order $p\le m$, including $m=0$. We write
\[
\widetilde E_{\mu,I,A}=\frac{\tau^{|A|}}{(p!)^2}e^{\Theta(t)}E_{\mu,I,A},\qquad \tau=P^{-H_0},
\]
where $H_0$ is a sufficiently large fixed constant. All $P^C$ bounds below may depend on this choice, except in the estimate for strictly lower simultaneous orders, where we specify the dependence. We use the square sum and the bootstrap assumption $\|\widetilde E(t)\|_2\le1$. In the support strip, \eqref{eq:SBM6} and $dr=a\,dq$ bound the array of weighted $H$ in slice $L^2$ by $P^C$. We record precise product conventions to handle unbounded $m$.

\medskip
\noindent\textbf{Step 1. Weighted products.} Let the norm at translation order $p$ include all words of that length in a Euclidean sum. At each fixed transfer of $p$ derivatives to three factors of orders $p_1,p_2,p_3$, the ratios of factorial weights, after summing over the possible placements, give
\begin{equation}\label{eq:SBM9} %
\binom{p}{p_1,p_2,p_3}^{-1}.
\end{equation}
Indeed, for each placement the sum of squares over words is a tensor product of the three sums, and the number of placements is the multinomial coefficient. The inequality holds as well with more factors and the corresponding coefficient. At a largest order $p_1$, reordering if needed, this inverse is at most $2^{-p_2-p_3}$, by inserting each smaller order successively. Thus fixed powers of $1+p_2$ and $1+p_3$ are harmless by discrete convolution with two summable sequences. We must avoid an uncompensated power of the largest order.

Here are the slice estimates used with \eqref{eq:SBM9}. In the following statements the word weights include $e^\Theta$ on every difference factor, which can only help in a product with two differences. We suppress the bounded powers $\tau^{\pm k}$. The $L^2_rL^2_\omega$ norm of $W$ (with radial measure $r^2dr$) is bounded in the full square sum by $P^C$. By radial integration, the corresponding norm of $V^AD^Iw$ in $L^\infty_rL^2_\omega$ costs $P^C\sqrt a/t$, as the fields vanish on the inside of \eqref{eq:SBM5}. For pointwise angular bounds in these two estimates we may borrow two rotations by the Sobolev inequality. When $|A|\le k-2$ this costs a fixed power of $P$ independent of $p$. Indeed, we ordered the simultaneous fields to the left of all the weighted translations. Only the single outside translation needs to be commuted past a rotation. Thus the angular estimate uses no factor growing with the largest translation order. The bounds apply also to $H$ by \eqref{eq:SBM6}, or by the exact simultaneous rotation rule including its single translation index.

For the background, the suprema of $V^AD^Iu$ and one more ordinary derivative with the factorial weights, summed in $I$ even with any fixed polynomial in $p$, cost $P^C$ by \eqref{eq:SBM3}. Indeed, applying the fixed number of simultaneous fields to the translations costs at most $k+1$ extra derivatives. The radius ratio for each translation is $aP^C$, small enough to absorb the number of words and fixed powers of $p+1$. Restricting the sum to $p\ge1$ gives $aP^C$. The same applies to $\zeta$.

\medskip
\noindent\textbf{Step 2. The equation for the array.} In the formulas below $Q=P_{-\omega}$, and $G$ acts diagonally on the derivative indices. With $\widetilde E$ viewed as a single Euclidean array, one has
\begin{equation}\label{eq:SBM10} %
\begin{aligned}
L\widetilde E&=(G+\Theta')\widetilde E+QJ_0+J_1,\\
\|J_0(t)\|_2&\le P^C/t,\\
\|J_1(t)\|_2&\le C\|\widetilde E(t)\|_2+P^C(\sqrt a/t+a/t^2).
\end{aligned}
\end{equation}
Here the standalone $C$ is independent of $M$; in particular, it contains no power of $P$. We detail this point.

First, the sole product with exactly one difference factor and all the derivatives on that factor gives $GW_{\mu,I,A}$, with all weights unchanged. We split $W=E+H$. For products with one outside-differentiated difference and every $D$ also on it, the rest of the terms containing $E$ are strictly lower in the number of simultaneous fields. They cost at most $\tau P^{C_0}\|\widetilde E(t)\|_2$ with $C_0$ independent of $H_0$. This uses only the undifferentiated or simultaneously differentiated old background in supremum and no angular embedding on the error. We fix $H_0>C_0+1$. If any $D$ falls on the background or a coefficient, the additional $a$ in the preceding bound gives a total at most $aP^C$ under the bootstrap assumption.

For the terms involving $H$ and exactly one difference, with all translations on that difference, we freeze all other factors at $r=t$. The change costs $aP^C$ in slice norm. The sum of these frozen terms minus $LH$ has range in $Q$ by \eqref{eq:SLCQ5}--\eqref{eq:SLCQ6} applied to the amplitude $(D^\circ)^IB$ instead of $B$. Indeed, this amplitude satisfies the same ray equation, since $D^\circ$ uses only $q$ derivatives and real multipliers independent of ray time. Its $q$ derivative in $LH$ cancels by projection. All remaining terms have weighted norm at most $P^C/t$, by \eqref{eq:SBM6} and $r\asymp t$. This is $QJ_0$. The exponential weight is applied to this identity after differentiating $H$.

Every other term with a difference can use at least one difference factor without the outside derivative, since the commuted difference of cubics is expanded in $u,w$. Such a factor gives $P^C\sqrt a/t$ in $L^\infty_rL^2_\omega$. With two such factors the cost is $P^Ca/t^2$. We put the factor with the outside derivative in $L^2_r$, or use the background supremum on the bounded region for a derivative of a coefficient. If the outside derivative is on the background, there may be two undifferentiated differences but no more. We place the factor with the most simultaneous fields in angular $L^2$ and the others in angular supremum. There is at most one factor with more than $k-2$ such fields. If the outside derivative falls on $\zeta$ or its commuted coefficients, three undifferentiated differences are possible. Then $t\ge1$, so the extra factor $\sqrt a/t$ is harmless. We use \eqref{eq:SBM9} to sum in the translation orders. The same reasoning applies to the mass terms. This proves \eqref{eq:SBM10}. In particular, we did not multiply a term with $E$ and no additional small factor by a large background bound, except for the displayed operator $G$.

\medskip
\noindent\textbf{Step 3. Weighted flux.} On the support of the difference, the real symmetric part of $P_\omega GP_\omega$ has norm at most $\Theta'(t)+aP^C$, by \eqref{eq:SBM4} and radial variation. In fact, the norm at the central ray is exactly $|h|\zeta|Qu|^2$ by \eqref{eq:GNT1}. Thus for every spinor $y$,
\begin{equation}\label{eq:SBM11} %
-\Re\langle y,(G+\Theta')y\rangle\le aP^C|y|^2+P^C|Qy|\,|y|.
\end{equation}
In passing to the cross terms the favorable contribution of $\Theta'$ on $Qy$ is discarded. For $t_0\le t\le2$ let $Z(t)$ be the supremum over $t\le s\le2$ and $0\le d\le C_0a$ of the square root of
\[
\int_{B_{s-d}}|\widetilde E(s)|^2+2\int_{\{r=s'-d,\ s\le s'\le2\}}|Q\widetilde E|^2r^2\,ds'\,d\omega.
\]
By integration in $d$, $\|Q\widetilde E\|_{L^2([t,2]\times B_{s'})}\le C\sqrt a\,Z(t)$, using the shell support and writing the spacetime region with the ball at its running time $s'$. Applying the charge identity and \eqref{eq:SBM10}--\eqref{eq:SBM11} gives
\begin{equation}\label{eq:SBM12} %
\begin{aligned}
Z(t)^2&\le P^Ca+C\int_t^2Z(s)^2\,ds+P^C\sqrt a\,Z(t)^2\\
&\quad+P^C\big(\sqrt{a/t}+\sqrt a\log(2/t)+a/t\big)Z(t).
\end{aligned}
\end{equation}
The first term on the second line uses $\|J_0\|_{L^2_{s,x}}\le P^C/\sqrt t$. We absorb the third term and apply Young's inequality. Since $a/t\ll1$ and $\sqrt t\log(2/t)$ is bounded, the backward Gronwall inequality with the absolute coefficient in front of the integral gives $Z(t)\le P^C\sqrt{a/t}$. This closes the bootstrap by \eqref{eq:SBM1} and the lower bound on $t_0$. For the affine graph $s=\varphi(x)$ we use the region $|x|\le s\le2$, $s\ge\max(t_0,\varphi(x))$. In the same backward charge identity the extra lower horizontal contribution and the lateral contribution are nonnegative on the controlled side. The volume terms on this subregion are bounded above by the same majorants from \eqref{eq:SBM10}--\eqref{eq:SBM12}. The slope margin and the restoration of $\tau^{-|A|}$ cost at most $P^C$. This proves \eqref{eq:SBM8}.

At truncation order at least one, the estimates and the spanning bound give spatial $H^2$ control on the balls, with constants allowed to depend on $M$ for this continuation argument. We use \eqref{eq:SCQB1} for the local continuation procedure. All truncations obey the same bounds by \eqref{eq:SBM9}, so monotone convergence gives the full estimate. This also shows why the factorial weights must be applied to differentiated fields before taking the supremum of the flux.
\end{proof}
\section{Two nearly real beams with an exactly prescribed trace at the pole}\label{sec:trace}
%

We give the geometry and the choice of profiles for one large transfer. The receiving pole is always the same physical direction $e_3$. The two source centers in the stereographic chart \eqref{eq:GNT2} are $d$ and $id$, with $0<d\le1/4$. They use the same chiral line and a common input phase. A fixed change of Lorentz frame after the axial boost makes the two centers antipodal and their two polarizations real up to a common phase. The short axis of each cap then lies in the direction used in \eqref{eq:RSTP1}.

\subsection{A fixed Lorentz map following the boost}

We use the physical width $\lambda>0$ and put
\begin{equation}\label{eq:BMG1} %
\begin{aligned}
\kappa&=\frac{\sqrt2\,d}{1+d^2},\qquad \ell=\frac\lambda\kappa,\qquad \alpha_0=1-i,\\
M_d&=e^{-i\pi\sigma_1/4}\frac1{\sqrt{\alpha_0}}\begin{pmatrix}\alpha_0&i\\0&1\end{pmatrix}\begin{pmatrix}\sqrt d&0\\0&1/\sqrt d\end{pmatrix},\qquad H_d=\diag(M_d,(M_d^\dagger)^{-1}).
\end{aligned}
\end{equation}
We take the principal square root. Since $\det M_d=1$, the action of $M_d$ by $Y\mapsto M_dYM_d^\dagger$ on $Y=tI+x\cdot\sigma$ defines a future Lorentz map $\Lambda_d$, by the determinant and positivity of $Y$ on the future timelike cone. We write
\[
\begin{aligned}
&(s,X)=\ell^{-1}\Lambda_d(t,x),&\qquad &\widetilde u(s,X)=\ell^{1/2}H_du(t,x),\\
&\Lambda_d(1,\nu)=D(\nu)(1,\nu'),&\qquad &E(\nu)=D(\nu)^{-1/2}H_dP_\nu.
\end{aligned}
\]
For $z=d\zeta$ and $\nu=\nu(z)$ as in \eqref{eq:GNT2}, one has
\begin{equation}\label{eq:BMG2} %
D(\nu)=\frac{d(|\alpha_0+i\zeta|^2+|\zeta|^2)}{\sqrt2(1+d^2|\zeta|^2)},\qquad D(e_3)=D_0=\sqrt2\,d.
\end{equation}
In fact $D(\nu)=|M_de_+(z)|^2$, and the lower block obeys the conjugate formula by $C\overline{M_d}C^{-1}=(M_d^\dagger)^{-1}$ with $C$ as in \eqref{eq:MVP1}. Thus $H_dP_\nu H_d^\dagger=DP_{\nu'}$, $E$ is an isometry of projected spinors, and $H_d^\dagger\beta H_d=\beta$. The area and phase identities are
\[
d\nu'=D^{-2}d\nu,\qquad x\cdot\nu-t=\ell D(\nu)(X\cdot\nu'-s).
\]
The first follows by differentiating the null-vector formula in a tangent direction and taking its Minkowski square, and the second by invariance of the Minkowski product. The operator $L$ transforms to $L\widetilde u=\ell^{3/2}H_d^{-\dagger}Lu$. Indeed, this follows on the covectors $(-1,\nu)$ from $H_d^{-\dagger}P_{-\nu}H_d^{-1}=DP_{-\nu'}$ by the identities with $\beta$. These covectors span. Consequently, the mass becomes $\ell\mu$ and the ray coefficient $\beta P_{-\nu}u$ becomes $\sqrt{\ell/D}\,E(\nu)\beta P_{-\nu}u$.

The source centers $\zeta=1,i$ go to $\nu'=e_1,-e_1$ respectively, each with $D=\kappa$. The receiving pole goes to $-e_2$. On upper spinors the normalized images at the centers are exactly
\begin{equation}\label{eq:BMG3} %
e^{-i\pi/8}(1,1)^t/\sqrt2,\qquad e^{-i\pi/8}(1,-1)^t/\sqrt2.
\end{equation}
Indeed, before the last unitary factor in \eqref{eq:BMG1} the two vectors are proportional to $(1,1)^t$ and $-i(1,-1)^t$ with the same constant. Their two eigenvalues under this unitary are $e^{-i\pi/4}$, $e^{i\pi/4}$. On lower spinors we apply $C$ and conjugate. The map and its inverse between $\zeta$ near the centers and $\nu'$ near $\pm e_1$ have bounded derivatives of all fixed orders independently of $d$. The same holds for $D/\kappa$ and the spin isometries there in the indicated coordinates. This follows directly after extracting $\sqrt d$ from the spinor formulas, or from the fixed map after the dilation $z\mapsto z/d$.

\subsection{Physical profiles with angle-dependent radial argument}

We fix a large integer $N$, a long radius $\gamma=N^{-4}$ and a short radius $\epsilon=N^{-E_0}$ as in \eqref{eq:RSTP1}, with $E_0>D+14$ in the use of \eqref{eq:RSTP1}. On the two patches about $\pm e_1$ we use smooth nonnegative bumps $\widetilde\chi_l$ of integral one, obtained from fixed bumps in $(\nu'_3/\gamma,\nu'_2/\epsilon)$ in the open unit square, $l=1,2$. We put
\begin{equation}\label{eq:BMG4} %
\chi_l(\nu)=D(\nu)^{-2}\widetilde\chi_l(\nu'),\qquad \rho(\nu)=\frac{(1+d^2)(1-\nu_3)}{2d^2}=\frac{(1+d^2)|\zeta|^2}{1+d^2|\zeta|^2}.
\end{equation}
The physical bumps have integral one, are supported within $O(d\gamma)$ of their centers, and $\rho=1+O(\gamma)$ there. In fact
\begin{equation}\label{eq:BMG5} %
\rho=\frac{D(\nu)}\kappa(1+\nu'_2),\qquad \frac{D_0}\ell=\frac{2d^2}{(1+d^2)\lambda}.
\end{equation}

We denote by $I_+(z)$, $I_-(z)$ the unit spinors in \eqref{eq:GNT2} placed in the corresponding blocks. For a sign $a\in\{+,-\}$ let $\bar a$ be the opposite sign. On the two source disks we allow arbitrary smooth projected spinors
\begin{equation}\label{eq:BMG6} %
Z(\nu)=x(\nu)I_a(z)+y(\nu)I_{\bar a}(z),\qquad |x-X_0|\le CN^{-2},\quad |X_0|=1,\quad |y|\le\lambda_{\rm mix}\le N^{-2}.
\end{equation}
Here $X_0$ is a common phase. In particular, it can be the actual phase of a preceding transfer. No accuracy relative to a prespecified phase is needed. We take the physical radiation
\begin{equation}\label{eq:BMG7} %
F(q,\nu)=2\pi\sqrt2\sum_{l=1}^2\chi_l(\nu)Z(\nu)f_l(-q/\rho(\nu)),\qquad u^0(t)=U_0(t)D_\lambda p,\qquad \cA p=F.
\end{equation}
The two scalar functions $f_l$ will be real.

\begin{proposition}\label{prop:BMG8} %
For any unit phase $n_0$ the profiles in \eqref{eq:BMG7} can be chosen so that the coefficient of $\beta P_{-e_3}u^0(t,te_3)$ in the receiving chiral line $I_{\bar a}(0)$, multiplied by $\sqrt{\ell/D_0}$, is exactly
\begin{equation}\label{eq:BMG8} %
b_*(s),\qquad s=tD_0/\ell,
\end{equation}
with $b_*$ as in \eqref{eq:RTPA2}. The other line is zero for $y=0$ and costs $O(\sqrt N\lambda_{\rm mix})$ in supremum in general. Both $q$ moments of orders zero and one vanish at each angle, and the support is in $-2<q<-1$. In the normalized coordinates of \eqref{eq:BMG1}, after a common constant phase rotation, the free radiation satisfies \eqref{eq:RSTP2} with $\lambda_{\rm mix}$ as its smaller chirality bound, reversing the real subspaces for a lower source. The constants are independent of $N$, $d$ and $\lambda$.
\end{proposition}

\begin{proof}
For $a=+$ we put $u_a(z)=z$, and for $a=-$ we put $u_a(z)=-\bar z$. In the physical spin frames the coefficient of the $l$th real control in \eqref{eq:BMG8} is
\begin{equation}\label{eq:BMG9} %
c_l=\int\chi_l(\nu)x(\nu)\frac{\sqrt{1+d^2}\,u_a(z)}{d\sqrt{1+|z|^2}}\,d\nu.
\end{equation}
Indeed, at $x=te_3$ the argument in \eqref{eq:BMG7} is exactly $t(1-\nu_3)/(\lambda\rho)=s$ by \eqref{eq:BMG5}. The overlap is as in \eqref{eq:GNT2}, and the remaining factor in \eqref{eq:FRPA2} is $\sqrt{2\ell/(\lambda D_0)}=\sqrt{1+d^2}/d$. The pair $(c_1,c_2)$ differs from $X_0(1,i)$ for an upper source and from $X_0(-1,i)$ for a lower source by $O(\gamma+N^{-2})$. As a real map, $C_*:(r_1,r_2)\mapsto c_1r_1+c_2r_2$ has inverse norm at most two for large $N$. We set
\begin{equation}\label{eq:BMG10} %
(f_1(s),f_2(s))=C_*^{-1}b_*(s).
\end{equation}
This proves the exact trace statement, including the error on the other line by the same formula with $y$ and $u_{\bar a}$. The phase at the pole after the Lorentz change is additionally multiplied by the fixed isometry $E(e_3)$. Thus one may also prescribe the phase in those coordinates. The choice of $n_0$ is independent of $X_0$. In particular, the expanding real line $(n_0-\sgn(h)Jn_0)/\sqrt2$ in \eqref{eq:RTPA3} can be prescribed freely.

For \eqref{eq:RTPA2} we choose its real bump to be a normalized product of translates and reflections of $e^{-1/t}\one_{t>0}$ supported on a closed subinterval of $(0,1/5)$. Then $\|f^{(b)}\|_\infty\le C^{b+1}(b!)^2$ for this bump, by the Cauchy estimate on the circle of radius $t/2$ at $t>0$, using $\Re(1/z)\ge c/t$ there. As in \eqref{eq:RTPA2}, the four pieces are translates up to the signs $(1,-1,-1,1)$, since each piece adds exactly $2\pi N$ to the phase. Thus $b_*$ and both $f_l$ have vanishing moments of orders zero and one and support in a fixed compact subinterval of $(1,2)$. The same moments persist under each real dilation in \eqref{eq:BMG7}, and the support assertion follows for large $N$. Moreover,
\begin{equation}\label{eq:BMG11} %
|f_l^{(b)}(s)|\le C\sqrt N(CN)^b(b!)^2\qquad(b\ge0).
\end{equation}
Indeed, $\Gamma'$ has derivatives bounded by $NC^{b+1}(b!)^2$ by the product rule. We differentiate $O'=\sgn(h)J\Gamma'O$ in \eqref{eq:RTPA2} and induct using $\sum_{j=0}^b\binom bj(j!)^2((b-j)!)^2\le3(b!)^2$. We then apply the product rule once more and use the bounded real inverse.

The exact free representation in the normalized frame has profile
\begin{equation}\label{eq:BMG12} %
\begin{aligned}
\widetilde F(q',\nu')&=\kappa^{-1/2}D^{5/2}E(\nu)F((D/\kappa)q',\nu)\\
&=2\pi\sqrt{2D/\kappa}\sum_l\widetilde\chi_l(\nu')E(\nu)Z(\nu)f_l(-q'/(1+\nu'_2)).
\end{aligned}
\end{equation}
Here the first equality uses the area factor $D^2$, the spin factor $\sqrt D$ and the physical to normalized field factor $\sqrt{\ell/\lambda}$. The second uses \eqref{eq:BMG5}. The new radial argument therefore varies only in the short direction. We multiply by the global phase $e^{i\pi/8}\overline{X_0}$ for the upper source or $e^{-i\pi/8}\overline{X_0}$ for the lower source. By \eqref{eq:BMG3} and \eqref{eq:BMG6} the dominant chirality is real up to $O(N^{-2}+\gamma)$, and the other costs $O(\lambda_{\rm mix})$. These estimates are absolute for the normalized polarization vectors. Every $q'$ derivative acts only on a real scalar. By \eqref{eq:BMG11} and $|\nu'_2|\le\epsilon$ this proves \eqref{eq:RSTP2} with majorant $\widetilde\chi_1+\widetilde\chi_2$, of integral two and supremum $O(N^{4+E_0})$. This also proves the required support and moment conditions.
\end{proof}

\subsection{Small common mixing and changes of the receiving direction}

An input vector at the center with dominant coordinate $x_0$ of modulus comparable to one and other coordinate $y_0$ of modulus $o(1)$ can first be straightened by \eqref{eq:MVP1}. We take the real parameter $a_0=(1-|y_0/x_0|^2)^{-1/2}$ and the complex one $b_0=a_0y_0/\bar x_0$ there. The resulting other coordinate is zero and the dominant one equals $x_0/a_0$. We divide out its modulus in the scalar normalization of the radiation. This global change of spin coordinates has bounded norm and inverse and commutes with \eqref{eq:BMG1}, since the charge conjugation intertwines the two chiral blocks by $C\bar MC^{-1}$. Consequently, a uniform perturbation of the input around this one vector produces a perturbation of comparable absolute size. The estimates in \eqref{eq:BMG6} require control of this variation across both caps, with the indicated accuracy on each component. A small common phase error alone causes no loss.

More explicitly, let $\omega=\nu(z')$ with $|z'|\le dh_0$ for $0<h_0\le1/10$. We keep the same physical time parameter $s=tD_0/\ell$ as in \eqref{eq:BMG8}. The radial argument on these rays changes to
\[
s\frac{1-\omega\cdot\nu}{1-e_3\cdot\nu}=s\frac{|\zeta-z'/d|^2}{|\zeta|^2(1+|z'|^2)}.
\]
The scaled overlaps in \eqref{eq:BMG9} change by $O(h_0)$, also with every fixed number of derivatives in the coordinate $z'/(dh_0)$. This follows by subtracting the same formulas with $u_a(z-z')$ and the additional denominator $\sqrt{1+|z'|^2}$. If $Nh_0\le1$, then on the entire time axis the trace in \eqref{eq:BMG8} changes by $O_b(N^{3/2}h_0)$ in the scaled $C^b$ norm for every fixed $b$, by \eqref{eq:BMG11}. The same estimate with an additional factor $\lambda_{\rm mix}$ holds for the change on the smaller component. The support of these traces is in a fixed compact positive time interval. In particular, for $h_0=O(e^{-N^{1/4}})$ the errors from this angular change are smaller than every fixed negative power of $N$.

\subsection{Separation of successive layers}

For $N_{j+1}=N_j^B$ with a fixed integer $B>1$, $d_{j+1}/d_j=e^{-N_j^{1/4}}$ and $\lambda_{j+1}/\lambda_j=e^{-\sqrt{N_j}}$, the relative pure Lorentz maps in \eqref{eq:BMG1} have norm at most $Ce^{N_j^{1/4}}$ and the relative spin matrices at most $Ce^{N_j^{1/4}/2}$, also for the inverses. Indeed, they are conjugate by a fixed matrix to the relative axial boost. The dilation ratio is comparable to $\exp(-\sqrt{N_j}+N_j^{1/4})$. Hence on any cut $s_{j+1}=R_{j+1}$ in the cone,
\begin{equation}\label{eq:BMG13} %
cR_{j+1}e^{-\sqrt{N_j}}\le s_j\le CR_{j+1}e^{-\sqrt{N_j}+2N_j^{1/4}}.
\end{equation}
This follows directly from the maximal and minimal time distortions of the axial boost on the unit cone. If $R_{j+1}$ is a fixed power of $N_{j+1}$, the upper bound tends to zero faster than every inverse power of $N_{j+1}$. The physical support $t-|x|\le2\lambda_n$ in frame $j\le n$ implies $s_j-|X_j|\le C\lambda_n/\lambda_j$, since $D\ge cd_j$ globally by \eqref{eq:BMG2}. These geometry bounds allow subexponential losses in $N_j$ under the change of frame.

\begin{remark}\label{rem:BMG-scope}
This argument calibrates the two real profiles for given input vectors. It does not control the actual coupled transfer through many layers, or the high transverse derivatives of the error at the top in \eqref{eq:RSTP3}. These are the subjects of Sections~\ref{sec:calibrate}--\ref{sec:matching}.
\end{remark}
\section{Calibrating the next pair by the true axial transfer}\label{sec:calibrate}
%

We give the prescription in the physical coordinates of \eqref{eq:SBM1}. Any common spin symmetry already used to express the old solution in these coordinates is kept fixed for this calculation. The construction uses only the true transfer of the preceding solution. In particular, it does not require its normalized expanding vector to agree with a fixed prescribed phase to the accuracy of the new angular width.

We use $k=8$ in \eqref{eq:SBM2}, $M$ the old integer, $N=M^B$ the new one for a fixed integer $B>1$, and
\[
d=\exp(-(1+o(1))M^{1/4}),\qquad \lambda=a=\exp(-(1+o(1))\sqrt M),\qquad R=e^{\sqrt M/6},\qquad P=e^{M^{1/3}}.
\]
The two angular radii in the new frame are those of \eqref{eq:BMG4}. The pole is $z=0$. We use the projected spin coordinates \eqref{eq:GNT2} and identify them with $\C^2$ equipped with the real Euclidean metric. We write $r(t,z)$ for the two coordinates of $\sqrt{\zeta(t)}\beta P_{-\omega}u(t,t\omega)$ where $\omega=\nu(z)$, and let $T(s,t,z)$ be the actual transfer from $t$ to $s$ for the real generator $2hJrr^t$. We use $r$ only in the ray estimates, reserving $|x|$ for the spatial radius.

\subsection{Hypotheses at the old interaction}

We assume \eqref{eq:SBM3}. On a time interval $0<t_-<t_+<2$ we use the reference vector $r_*(t)$ supported in one chiral coordinate, there equal to $\sqrt\tau\,b_*(\tau t)$ from \eqref{eq:RTPA2} at integer $M$, allowing any fixed phase in that formula. We take the interval to contain the support of this profile. We set
\[
\Gamma(t)=|h|\int_0^t|r_*(s)|^2ds,\qquad G_*=\Gamma(2)=8\pi M.
\]
We suppose
\begin{equation}\label{eq:BCH1} %
\begin{aligned}
\int_{t_+}^2|r(t,0)|^2dt&\le CM^{1/12},\\
\|r(\cdot,0)-r_*\|_{L^2(t_-,t_+)}&\le CM^{-20},\\
\int_0^{t_-}|r(t,0)|^2dt&\le CM^{-20},\\
\sup_{|z|\le4d}\|\partial_z^\alpha r(\cdot,z)\|_{L^2(0,2)}&\le e^{CM^{1/8}}\qquad(1\le|\alpha|\le9).
\end{aligned}
\end{equation}
The angular derivatives here use the two real coordinates of $z$ and are unscaled. In the second line an error on the other chirality is allowed and is included in the norm. The time scale $\tau$ need not be bounded. It disappears on changing the variable in the ray integral.

\begin{proposition}\label{prop:BCH} %
Under \eqref{eq:BCH1} one can choose the next terminal radiation with two real profiles and a common projected vector of norm $\exp(-8\pi M+O(M^{1/12}))$. Its transported polarization at time zero, after one constant symmetry, satisfies \eqref{eq:BMG6} with both errors bounded by $\exp(-M^{1/6})$, including derivatives through order nine in $z/d$. The effective profiles there give exactly \eqref{eq:BMG8} in the dominant receiving coordinate. The physical terminal radiation satisfies the support and moment conditions of \eqref{eq:BMG7}. Its transported primitive satisfies \eqref{eq:SBM4}, in the sense of admitting the indicated rate majorant for the background, and \eqref{eq:SBM6}--\eqref{eq:SBM7} for the translations specified below. For every fixed $m\ge0$ the terminal increment in $H^m$ costs at most $\exp(-8\pi M+o(M))$.
\end{proposition}

\begin{proof}
\textbf{Step 1. An angularly uniform majorant.} The last hypothesis in \eqref{eq:BCH1} implies
\begin{equation}\label{eq:BCH2} %
\Big\|\sup_{|z|\le3d}|r(t,z)-r(t,0)|\Big\|_{L^2_t}\le Cde^{CM^{1/8}}.
\end{equation}
Indeed, we rescale to the fixed disk for $z/d$. The first two derivatives of the difference cost $O(de^{CM^{1/8}})$ in spacetime $L^2$, and the same is true of its value by the fundamental theorem of calculus along line segments and Minkowski's inequality. We use the $H^2$ embedding in the sphere chart at each time. We choose
\[
b(t)=\Big(|h|\sup_{|z|\le3d}|r(t,z)|^2-\Gamma'(t)\Big)_+.
\]
On the middle interval the integral of the absolute difference of the squared lengths at the pole costs $O(M^{-19})$ by the Cauchy--Schwarz inequality. The angular change costs $O(\sqrt M\,de^{CM^{1/8}}+d^2e^{CM^{1/8}})$ on the whole strip by \eqref{eq:BCH2}. Consequently,
\begin{equation}\label{eq:BCH3} %
\int_0^2b\le CM^{1/12},\qquad \Theta(t)=\Gamma(t)+\int_0^tb.
\end{equation}
For the time range of \eqref{eq:SBM5} the angular enlargement is at most $P^CR^{-1/2}=o(d)$, so this proves the required \eqref{eq:SBM4}.

As in \eqref{eq:RTPA11}, the norm of the symmetric part of $2hJrr^t$ is $|h||r|^2$ also in real dimension four. Thus for $s\le t$ both the transfer and its inverse on the given disks cost at most $e^{\Theta(t)-\Theta(s)}$. Moreover,
\begin{equation}\label{eq:BCH4} %
\sup_{|z|\le3d}|\partial_z^\alpha T(s,t,z)|\le Ce^{\Theta(t)-\Theta(s)}e^{CM^{1/8}}\qquad(|\alpha|\le9).
\end{equation}
Indeed, the positive derivatives of the generator through this order have $L^1_t$ norm at most $e^{CM^{1/8}}$ at each angle, by \eqref{eq:BCH1} and the Cauchy--Schwarz inequality. We differentiate the evolution by inserting these derivatives between true propagators. Each ordered integral uses at most nine insertions, and the exponents of the intervening propagators add up to exactly $\Theta(t)-\Theta(s)$. This proves \eqref{eq:BCH4}.

\medskip
\noindent\textbf{Step 2. Removing the outer segment at one point.} Let $v$ be the expanding real unit vector of \eqref{eq:RTPA3} in the active coordinate of $r_*$. The reference transfer from $t_+$ to $t_-$ maps $v$ to $e^{G_*}v$. The $L^1$ difference of generators at the pole over this interval is $O(M^{-19})$ by the second bound in \eqref{eq:BCH1}. On this interval the integral of $b$ is also $O(M^{-19})$. Duhamel's formula with the same additivity of exponents as in \eqref{eq:BCH4} gives
\[
e^{-G_*}T(t_-,t_+,0)v=v+O(M^{-19}).
\]
The transfer from $t_-$ to zero differs from the identity by $O(M^{-20})$. We put
\begin{equation}\label{eq:BCH5} %
Y^0=e^{-G_*}T(t_+,2,0)^{-1}v,\qquad Z^0=T(0,2,0)Y^0=v+O(M^{-19}).
\end{equation}
Thus $|Y^0|=\exp(-G_*+O(M^{1/12}))$, using both bounds for the outer transfer. In the active and remaining coordinates we write $Z^0=(x_0,y_0)$. We use the constant map $H$ of \eqref{eq:MVP1} with parameters
\[
a_0=(1-|y_0/x_0|^2)^{-1/2},\qquad b_0=a_0y_0/\bar x_0.
\]
Then $HZ^0=(x_0/a_0,0)$ and $\|H-I\|=O(M^{-19})$. We define
\begin{equation}\label{eq:BCH6} %
\alpha_*=|x_0|/a_0,\qquad Y=Y^0/\alpha_*,\qquad Z(t,z)=HT(t,2,z)Y,\qquad X_0=x_0/|x_0|.
\end{equation}
Here $H$ acts on the two projected coordinates by the real map following \eqref{eq:MVP1}. The active entry of $Z(0,0)$ is exactly $X_0$ and the other vanishes. We use this actual phase for the next pair. By \eqref{eq:BCH3}--\eqref{eq:BCH4}, for $|\alpha|\le9$,
\[
e^{\Theta(t)}|\partial_z^\alpha Z(t,z)|\le e^{CM^{1/8}}.
\]
It follows that
\begin{equation}\label{eq:BCH7} %
\sup_{0\le t\le2}e^{\Theta(t)}\|Z(t,d\,\cdot)-Z(t,0)\|_{C^9(|\cdot|\le3)}\le Cde^{CM^{1/8}}\le e^{-M^{1/6}}.
\end{equation}
Only the zeroth derivative uses the mean value theorem. This is why an inverse power accuracy in \eqref{eq:BCH1} suffices even when the two new widths are much smaller.

\medskip
\noindent\textbf{Step 3. Two scalar profiles at the physical top.} We use $Z(0,z)$ of \eqref{eq:BCH6} as the two coordinates of the source in \eqref{eq:BMG6}. We apply \eqref{eq:BMG9}--\eqref{eq:BMG10} to choose the real functions $f_1,f_2$ for the new integer $N$, with the desired common output phase parameter of \eqref{eq:RTPA2}. We use at time two the free wave at scale $a$ with radiation
\begin{equation}\label{eq:BCH8} %
F^{\rm top}(q,\nu)=2\pi\sqrt2\sum_{l=1}^2\chi_l(\nu)f_l(-q/\rho(\nu))Y^{\rm sp}(\nu).
\end{equation}
Here and below the superscript denotes the spinor in \eqref{eq:GNT2}. In particular, $Y$ has constant coordinates. The top vector may be mixed. The nearly real condition is needed at the output of the old interaction. The scalar functions pass unchanged through the real transfers. Therefore, after transport to zero and the symmetry $H$, the effective radiation is exactly \eqref{eq:BMG7} with the chosen $Z(0,z)$. This gives \eqref{eq:BMG8} and the stated support and moments. After \eqref{eq:BMG12}, its angular derivatives through order nine satisfy \eqref{eq:FAR1}, with the smaller chirality bound, for example, $e^{-M^{1/6}}$ as in \eqref{eq:BCH7}. In fact, derivatives on the bumps cost at most a fixed power of $N$ per derivative. The factors from differentiating the argument in \eqref{eq:BMG12} a fixed number of times in angle, also after $j$ radial derivatives, cost a fixed polynomial in $N$ and $1+j$ besides \eqref{eq:BMG11}. We absorb this polynomial in $1+j$ into an enlarged constant to the power $j+1$.

For each fixed $m\ge0$, the angular $L^2$ cost of \eqref{eq:BCH8} with up to $m$ radial derivatives is bounded by $C_m|Y|d^{-1}N^{C_m}$. Indeed, the pullback of each normalized bump costs at most $Cd^{-1}(\epsilon\gamma)^{-1/2}$ in $L^2$ by \eqref{eq:BMG2} and the area transformation. The compact primitive gives the same estimate at low frequencies. Hence \eqref{eq:FRPA2} bounds the $H^m$ norm of the wave at time two by $C_m|Y|d^{-1}N^{C_m}(a+a^{1-m})$, which proves the stated exponential bound.

\medskip
\noindent\textbf{Step 4. Translations following the new frame.} We take as the first four physical translations in \eqref{eq:SBM2}
\begin{equation}\label{eq:BCH9} %
D_\rho=N^{-3}\ell(\Lambda_d^{-1})^\mu{}_\rho\partial_\mu\quad(0\le\rho\le3),\qquad D_4=\epsilon^{-1}D_2.
\end{equation}
Thus the corresponding derivatives in the new coordinates are $N^{-3}\partial_{s,X}$ and $N^{-3}Y_{\rm tr}$, where $Y_{\rm tr}=\epsilon^{-1}\partial_{X_2}$. All coefficients after factoring out $a$, and those of a right inverse of the spanning map, are at most $P^C$, by $\ell/a=\kappa^{-1}$, \eqref{eq:BMG1} and the choices of $d,N,\epsilon$. By the phase identity following \eqref{eq:BMG2}, the coefficients of $\partial_q$ in $D^\circ$ are
\begin{equation}\label{eq:BCH10} %
N^{-3}\frac{D(\nu)}\kappa(-1,\nu'),\qquad N^{-3}\frac{D(\nu)}\kappa\frac{\nu'_2}\epsilon.
\end{equation}
Each is bounded by $CN^{-3}$ on the actual source disks. The good bound is needed only on the supports of the amplitudes and their derivatives. Their angular derivatives through order nine may cost $P^C$.

Let $B(t,q,\omega)$ be the primitive of \eqref{eq:BCH8} transported by $T(t,2,z)$ before applying $H$, in physical spin coordinates. It solves \eqref{eq:SLCQ2}. With up to nine time and angular derivatives in total, its amplitude factor $T(t,2,z)Y$ has bound $P^Ce^{-\Theta(t)}$. Pure angular derivatives use \eqref{eq:BCH4}. For any time derivatives we use the ray equation, \eqref{eq:SBM3}, and smoothness of the projected frames on the fixed chart. All physical angular derivatives of the other fixed factors through these orders cost $P^C$, allowing a fixed polynomial in the radial derivative order from the chain rule for $\rho$. For a word $I$ of length $p$, $(D^\circ)^I$ applies $p$ radial derivatives with the product of the multipliers \eqref{eq:BCH10}. At most nine multipliers are differentiated in any of \eqref{eq:SBM6}, giving at most $C(1+p)^9$ placements, at a total cost $P^C$ on the differentiated factors. The remaining factors retain the bound $CN^{-3}$ each. The radial derivatives on the real profiles, including any further fixed number of them, cost at most $CN^C(1+p)^C(CN)^p(p!)^2$ by \eqref{eq:BMG11}. After the factorial weights, the $5^p$ possible words and any fixed exponential weight in place of $2^p$, the bound at order $p$ is therefore
\[
P^C(1+p)^C(C'/N^2)^p.
\]
The constants are independent of the order $p$. Summation proves \eqref{eq:SBM6}.

At time two all jets are free, since $\zeta$ is flat there. The radiation of $V^AD^I$ on the free wave is $\partial_q\widehat V^A(D^\circ)^IB(2)$ by \eqref{eq:FSTA3}--\eqref{eq:FSTA5}. The verification uses the order of the operators as displayed. Applying the latitude estimate \eqref{eq:FSTA5} with one angular derivative and the additional radial derivatives just allowed gives \eqref{eq:SBM7}, including the time components by the free equation. Each support is inside the same fixed negative interval and the two moments persist. No positive power of the number of translations has been left without the summable factor $(C'/N^2)^p$.

\medskip
\noindent\textbf{Step 5. Evaluating at the finite face.} In the new frame on $s=R$ the physical ray time is $t=\ell R/D(\nu)$. On the two source disks this time and all its fixed-order derivatives in the normalized angular coordinates cost at most
\[
CaR/d^2=\exp(-(5/6+o(1))\sqrt M).
\]
By \eqref{eq:SBM3} and the time derivative estimate for $Z$ above, substituting this time in place of zero costs at most $P^CaR/d^2$ in the normalized angular norm through order eight. The same bound holds for positive $(s\partial_s)$ derivatives with total order at most eight, since each contains a positive power of $t$. This is a comparison of the transported amplitudes on rays. To apply \eqref{eq:FAR3} one also needs the comparison of the arrays off the rays on the finite face; see Section~\ref{sec:matching}.
\end{proof}
\section{Matching the transmitted wave to its free pulse on a boosted face}\label{sec:matching}
%

We use \eqref{eq:SBM1}--\eqref{eq:SBM8} with the coordinates of \eqref{eq:BMG1}, writing $a$ for the physical width, $\ell=a/\kappa$ and $\Lambda=\Lambda_d$. Here $N$ is the new large integer, a fixed power of $M$. We write $n(\omega)=(-1,\omega)$ for the covector denoted by $N$ in \eqref{eq:SBM2}. The constants $P^C$ have the convention of \eqref{eq:SBM1}. We assume $d^{-1}\le P^C$ and take $\epsilon=N^{-E}$ as in \eqref{eq:FAR1}. Let $H$ be $H_d$, allowing also a constant spinor symmetry of the equation commuting with the simultaneous Lorentz action and the projections, bounded together with its inverse by $P^C$. This includes a constant phase rotation.

We use the following translations, with corresponding primed fields in coordinates $(s,X)=\ell^{-1}\Lambda(t,x)$:
\begin{equation}\label{eq:BEN1} %
\begin{aligned}
D_j&=\ell N^{-3}(\Lambda^{-1})^\mu{}_j\partial_\mu,&\qquad D'_j&=N^{-3}\partial'_j\qquad(0\le j\le3),\\
D_4&=\epsilon^{-1}D_2,&\qquad D'_4&=N^{-3}Y,\qquad Y=\epsilon^{-1}\partial_{X_2}.
\end{aligned}
\end{equation}
These satisfy the spanning hypothesis of \eqref{eq:SBM1}. We use the exact pullbacks including all scalar factors. In particular, there is no matrix norm loss per translation.

We continue $B$ by its ray equation down to zero. With $\Lambda(1,\omega)=D(1,\omega')$ we define
\begin{equation}\label{eq:BEN2} %
B'(q',\omega')=\sqrt\kappa\,DHB(0,Dq'/\kappa,\omega),\qquad p^0=U_0(s)p',\qquad \cA p'=\partial_{q'}B'.
\end{equation}
This is a projected profile. The derivative of \eqref{eq:BEN2} agrees with the radiation transformation in \eqref{eq:BMG12}, with real scalar multipliers also when the additional symmetry is real linear.

\begin{proposition}\label{prop:BEN} %
In the notation of \eqref{eq:SBM2}, transport $w'=\ell^{1/2}Hw$ and $u'=\ell^{1/2}Hu$ by the coordinate change. On the new face $s=R$ set $z=w'-p^0$. Assume that the top $\{s=R,\ |X|\le R\}$ is in the region of \eqref{eq:SBM8}, using the lower endpoint specified below. Then
\begin{equation}\label{eq:BEN3} %
\Big(\sum_{I,|A|\le k}\frac{\|(V')^A(D')^Iz(R)\|^2_{H^1(B_R)}+\|\partial_s(V')^A(D')^Iz(R)\|^2_{L^2(B_R)}}{(|I|!)^4}\Big)^{1/2}\le P^CR^{-1/2}.
\end{equation}
Here $V'$ is the simultaneous family in the new coordinates. In particular, the top error $e_0$ of \eqref{eq:FAR3} for $m=6$ satisfies
\begin{equation}\label{eq:BEN4} %
e_0\le P^CR^{-1/2}\le e^{-\sqrt M/18}.
\end{equation}
On $T\le s\le R$ the background cost in \eqref{eq:FAR3} is at most $P^C\sqrt a$, also on the entire balls, and the new mass is $\ell\mu$. Thus if \eqref{eq:FAR1} holds for $\partial_{q'}B'$ with small chirality parameter $\lambda$, then the incident cost in \eqref{eq:FAR3} is at most
\begin{equation}\label{eq:BEN5} %
e\le P^C(R^{-1/2}+\sqrt{aR})+\lambda.
\end{equation}
Here the physical mass parameter is bounded.
\end{proposition}

\begin{proof}
\textbf{Step 1. The graph and the comparison of arrays.} The map $X\mapsto(t,x)=\ell\Lambda^{-1}(R,X)$ on $B_R$ is a spacelike affine graph in $x$. Its slope margin is at least $P^{-C}$, since $\Lambda$ and its inverse have norm at most $P^C$. Indeed, the time row of $\Lambda$ has Minkowski norm one. The measure change from $dx$ to $dX$ costs at most $P^C\ell^{-3}$, by the induced spacelike volume element. Throughout the graph $aR/P^C\le t\le aRP^C$, by the same Lorentz bounds on the unit cone. We use a lower endpoint $t_0$ equal to half the minimum time there. This is allowed by \eqref{eq:SBM1} and \eqref{eq:SBM8}.

The exact transformation of each entry $\partial'_\mu(V')^A(D')^Iw'$ is a linear combination of the entries $\partial_\nu V^{A'}D^Iw$ with the same $I$ and $|A'|=|A|$, with constant matrices of norm at most $P^C\ell^{3/2}$. This follows from the Lorentz Lie algebra action on the simultaneous generators as in \eqref{eq:SLG4}. Scaling commutes with those generators, and \eqref{eq:BEN1} gives the translation identity before any of the simultaneous generators act. The factor $\ell^{3/2}$ consists of the spinor dilation and the one outside translation. We denote this linear transformation of the array by $\cL$. Therefore \eqref{eq:SBM8} and the measure change show that the transformed array differs from $\cL H_{\cdot,I,\cdot}$, where here $H_{\mu,I,A}$ means \eqref{eq:SBM2}, by at most $P^CR^{-1/2}$ in the weighted square sum on the graph. We discarded the favorable weight $e^{\Theta(t)}\ge1$.

We specify the leading term of this transformed array. We put $r'=|X|$ and $q'=r'-s$. Both the comparison and the actual difference are supported in $-C_1\le q'\le0$ inside the new ball, for a fixed $C_1$. Indeed, $t-|x|=\ell\min_\nu D(\nu)(s-X\cdot\nu')$ and $D(\nu)\ge c\kappa$ on the entire sphere by \eqref{eq:BMG2}, with an absolute $c>0$. We use \eqref{eq:SBM5} and the support of the profile. The same bound for $p^0$ follows from \eqref{eq:BEN2} and \eqref{eq:FRPA2}. On this shell we write $\omega'=X/r'$ and let $\omega$ be the corresponding old angle on the central ray. At $s=R$ we have
\begin{equation}\label{eq:BEN6} %
\begin{aligned}
t&=\ell R/D+O(\ell P^C),\qquad r=\ell r'/D\,(1+O(P^C/R)),\qquad x/r=\omega+O(P^C/R),\\
q&=Dq'/\kappa+O(P^C/R).
\end{aligned}
\end{equation}
The time and angle formulas follow by linearity and division by a radius bounded below by $\ell R/P^C$. For $q$ we use $(r-t)(r+t)=\ell^2(r'-s)(r'+s)$. Each fixed number of angular derivatives of $D$, $1/D$ and of the angular map in either direction costs $P^C$ by \eqref{eq:BMG1}.

Let $B_I=(D^\circ)^IB$. Its ray equation is the same as for $B$, since the coefficients of $D^\circ$ are real and independent of $t,q$. On $0\le t\le aRP^C$,
\begin{equation}\label{eq:BEN7} %
\partial_t\widehat V^AB_I=\sum_{|A'|\le|A|}C_{A,A'}(t,\omega)\widehat V^{A'}B_I,
\end{equation}
with real-linear coefficient matrices bounded by $P^C$. In fact, we commute $\partial_t$ as in \eqref{eq:SLCQ5} and differentiate the matrix equation by the ordinary parts of the hatted fields. The $q$ actions and the $1/r$ weight parts are scalar, and commutators with the spin matrices are of order zero. The ordinary coefficient derivatives in \eqref{eq:BEN7} use only finitely many derivatives of the background and are bounded by \eqref{eq:SBM3}. The same formulas hold after $q$ derivatives outside the hats. One ordinary angular derivative of \eqref{eq:BEN7} requires one further ordinary derivative on the matrices. Thus \eqref{eq:SBM6} continues to zero, if needed, with its exponential time weight discarded, by integration over length $aRP^C$. The coefficient bound is uniform in $I$.

In $\cL H_{\cdot,I,\cdot}$ we replace the time in the commuted profiles by zero, the angle and transverse arguments by $\omega$ and $Dq'/\kappa$, and $r$ by $\ell r'/D$. After summing with weights $(|I|!)^{-2}$, the cost in $L^2(B_R)$ is at most
\begin{equation}\label{eq:BEN8} %
P^C(aR+1/R).
\end{equation}
Indeed, \eqref{eq:BEN7} bounds the time change by the first term. For the other changes we use the angular and $q$ derivatives in \eqref{eq:SBM6} on the entire commuted expression, including the translation factors. The transformed prefactor is bounded by $P^C/R$ and the shell volume is $O(R^2)$. There is no differentiation of a product of unboundedly many translation factors outside the bounds of \eqref{eq:SBM6}.

\medskip
\noindent\textbf{Step 2. An exact identity at the leading order.} We put $(D'_j)^\circ=N^{-3}n_j(\omega')\partial_{q'}$ for $0\le j\le3$, and $(D'_4)^\circ=\epsilon^{-1}(D'_2)^\circ$. After the replacements in \eqref{eq:BEN8} the transformed principal array equals
\begin{equation}\label{eq:BEN9} %
H'_{\mu,I,A}=\frac{n_\mu(\omega')}{r'}\partial_{q'}(\widehat V')^A((D')^\circ)^IB'.
\end{equation}
In the primed hats we drop time derivatives, since $B'$ is independent of $s$. For translations the identity follows from $n(\omega)\Lambda^{-1}=Dn(\omega')$ and $\ell/a=1/\kappa$. This gives the identity for every word before taking any estimates. For the simultaneous fields one may check the following limiting identity, using only fixed words, with no rate of convergence needed. We freeze $B$ at time zero and take the test field $\sqrt aB(0,q,\omega)/r$ at large old radii. In new variables we put $s=L\tau$, $r'=L\tau+q'$, and send $L$ to infinity with $\tau$ in a compact subinterval of $(0,\infty)$. After multiplying the transformed test field by $r'$, its limit is exactly \eqref{eq:BEN2} by \eqref{eq:BEN6}, with convergence in all fixed derivatives of $\tau,q',\omega'$ by the smooth formulas. The conjugated translations and simultaneous operators on amplitudes have smooth coefficients at $1/L=0$ and restrict there to the displayed principal translations and \eqref{eq:SLG5}. This follows directly by the product rule; for instance, a boost sends $q'$ to $-\omega'_jq'$ and acts on $1/r'$ with relative coefficient $-s\omega'_j/r'$. Likewise, on the old side the restriction is the old hatted action with zero time derivative on the profile. All time Euler derivatives on the jets at zero in \eqref{eq:BEN8} vanish by smoothness. The exact transformation of the test field and its derivatives consequently gives \eqref{eq:BEN9}, after removing the common radial prefactor. This is the equality of the limiting expressions for each $I$. The quantitative errors for the actual fields have already been estimated simultaneously in \eqref{eq:BEN8}.

The same identity without the outside derivative, or the conjugation of the amplitude operators just proved, gives
\begin{equation}\label{eq:BEN10} %
\sum_{I,|A|\le k}\frac1{(|I|!)^2}\sum_{j\le2}\sup_{q'}\|\partial_{q'}^j(\widehat V')^A((D')^\circ)^IB'\|_{C^1_{\omega'}}\le P^C.
\end{equation}
Indeed, this expression before angular differentiation is a finite combination of the corresponding old commuted profiles at zero, times the single factor $\sqrt\kappa DH$ and the fixed-order changes of the Lie algebra basis. The one angular derivative uses the extra $q$ derivative in \eqref{eq:SBM6} for the composition. All $P^C$ changes here are at fixed order.

\medskip
\noindent\textbf{Step 3. The free array and the incident norm.} For clarity, we write $A'=(\widehat V')^A((D')^\circ)^IB'$. By the free formulas \eqref{eq:FSTA3}, the radiation of $\partial'_\mu(V')^A(D')^Ip^0$ is $n_\mu\partial_{q'}^2A'$. This also follows by integration by parts on angles in \eqref{eq:FRPA2}. In the shell $r'=R+q'$ its value on the upper face is
\[
\frac1{r'}\int_{-C_1}^{q'}\cM_{1-(q'-y)/r'}\big(n_\mu\partial_y^2A'(y,\cdot)\big)(\omega')\,dy,
\]
where $\cM_v$ is the normalized latitude average at scalar product $v$. Replacing the average by the identity gives \eqref{eq:BEN9}. The pointwise cost of this replacement is at most $CR^{-3/2}\sup_y\|\partial_y^2A'\|_{C^1}$, since the geodesic distance to the base direction is $O(R^{-1/2})$ there. By \eqref{eq:BEN10} and the volume bound, the weighted array error in $L^2(B_R)$ is $P^CR^{-1/2}$. Combining this with \eqref{eq:BEN8} and the graph error proves the estimates of \eqref{eq:BEN3} for the outside derivative. The zeroth order follows by integrating the radial derivative on the fixed width shell, using vanishing on its inside. This proves \eqref{eq:BEN3} in full.

To pass to \eqref{eq:FAR2}, we commute the leftmost $\partial_x^\alpha Y^l$ through $V^A$ in that formula, using the new coordinates. At most $m$ commutators are used, and every commutator replaces one translation by a linear combination of translations. It may replace a $Y$ by $\epsilon^{-1}$ times an ordinary derivative. The total coefficient loss is bounded by $C_m(1+j_I)^m\epsilon^{-m}$ with $j_I$ as in \eqref{eq:FAR2}, and the total translation count is $j_I+|\alpha|$. All resulting unweighted derivatives are thus entries from \eqref{eq:BEN3} times $N^{3(j_I+|\alpha|)}$. After restoring their factorials, the remaining weight ratio in \eqref{eq:FAR2} is bounded by $C_mN^{2m-j_I}(1+j_I)^{2m}$. The polynomial number of canonical multi-indices at each order and all these fixed powers are absorbed in the square sum by $N^{-j_I}$, at total cost $P^C$. This gives \eqref{eq:BEN4}, since $P^CR^{-1/2}=\exp(-\sqrt M/12+o(\sqrt M))$.

Finally, $u'$ on $0\le s\le R$, $|X|\le s$, only sees $0\le t\le aRP^C<1$. The Gevrey bound \eqref{eq:SBM3} after the coordinate change costs at most $P^C\sqrt a\,(aP^C)^j(j!)^2$ on each ordinary derivative of order $j$. Every simultaneous field introduces at most one more derivative with a linear coordinate coefficient of size $O(R)$, or a bounded spin term. Positive powers of $R$ are therefore accompanied by at least the same powers of $aP^C$. Differentiating these coefficients only lowers their degree and costs a fixed polynomial in the translation count. After the factorials in \eqref{eq:FAR2}, one can sum the remaining geometric majorant since $\epsilon^{-1}aP^C\ll1$ and $aRP^C\ll1$. This proves the asserted background estimate. The transformed mass obeys $|\ell\mu|R\le P^CaR$, which proves \eqref{eq:BEN5}.
\end{proof}
\section{Recovery of the physical derivatives and comparison along rays}\label{sec:recovery}
%

We record the derivative bounds passed from one insertion to the next and the error in the coefficient of the ray equation. These implications use the one-step estimates, with their hypotheses imposed at the respective faces.

We use \eqref{eq:SBM1} with parameter $M$, put $N=M^B$ for a fixed $B>4$, and use $a=\lambda$ and $\ell=\lambda/\kappa$ from \eqref{eq:BMG1} for the new beams. Suppose $d^{-1}\le P^C$ and $P=\exp(M^{1/3})$. The fixed polynomial exponents in \eqref{eq:FAR1}--\eqref{eq:FAR4} and \eqref{eq:RGEV1}--\eqref{eq:RGEV2} are independent of $M$. The old physical solution $u$ satisfies \eqref{eq:SBM3}. We denote the new solution by $v=u+w$. We write $\tilde v$ and $\tilde u$ for the normalized fields of \eqref{eq:BMG1}, allowing also a constant spin change as in \eqref{eq:MVP1} with uniformly bounded norm and inverse. We write $p$ for the new normalized free wave. We use \eqref{eq:SBM6}--\eqref{eq:SBM8} in the exterior down to the minimum physical time of the face $s=R$, and
\[
\begin{aligned}
&T\le s\le R:&\qquad \tilde v&=\tilde u+p+z_F\quad\text{as in \eqref{eq:FAR4}},\\
&0\le s\le T:&\qquad \tilde v&=p+z_G\quad\text{as in \eqref{eq:RGEV2}}.
\end{aligned}
\]
We take all ordinary translation orders in the two estimates, and denote by $\eta$ the sum of their incoming smallness parameters. We use $T=N^D$ and $R=\exp(\sqrt M/6)$. Here $k,m$ are the fixed orders of \eqref{eq:SBM2} and \eqref{eq:FAR2}.

\begin{proposition}\label{prop:BRT} %
Uniformly in all ordinary physical translation words $\partial^j$ of length $j$,
\begin{equation}\label{eq:BRT1} %
\sup_{0\le t\le2,\ |x|\le t}|\partial^jv|\le e^{C\sqrt M(j+1)}(j!)^2.
\end{equation}
In particular, the right side can be taken to be $\exp(N^{1/8})$ for $0\le j\le k+3$, and at every order the bound implies \eqref{eq:SBM3} with new parameter $N$ and exponent constant one, for sufficiently large $M$.

We write $Q=P_{-\omega}$ in the normalized frame and put
\[
b_v(s,\omega)=\beta Q\tilde v(s,s\omega),\qquad b_p(s,\omega)=\beta Qp(s,s\omega).
\]
For some fixed exponents we define $\delta_*=N^C\eta+P^C\sqrt{aR}$. Then, with constants enlarged if necessary,
\begin{equation}\label{eq:BRT2} %
\begin{aligned}
\|b_v-b_p\|_{L^2(0,R;C^{m-2}_\omega)}&\le\delta_*,\\
\|\beta Qz_F(s,s\omega)\|_{L^2(T,R;C^{m-2}_\omega)}&\le N^C\eta/T.
\end{aligned}
\end{equation}
In particular, on a fixed sufficiently small disk about the receiving pole $-e_2$, the entire ray energy of $b_v$ over $T\le s\le R$ is at most $\delta_*^2$ at each angle. With $J=-i$, the real generators satisfy
\begin{equation}\label{eq:BRT3} %
\sup_\omega\int_0^R\|2hJ(b_vb_v^t-b_pb_p^t)\|\,ds\le C_h(\sqrt N+\delta_*)\delta_*.
\end{equation}
The same bound applies to the integral of the absolute difference of the two symmetric-part norms $|h||b|^2$.
\end{proposition}

\begin{proof}
The norms of the Lorentz and spin matrices and their inverses in \eqref{eq:BMG1} cost $P^C$. The face $s=R$ has physical times between $aR/P^C$ and $aRP^C$, by the time distortion on the cone. From \eqref{eq:SBM3}, for every word of normalized translations we have
\begin{equation}\label{eq:BRT4} %
\sup_{0\le s\le R}|\partial^j\tilde u|\le\sqrt aP^C(aP^C)^j(j!)^2,
\end{equation}
where all spatial suprema are on the corresponding cone balls. The dilation gives $\ell^{1/2+j}$, and the number of terms from transforming each translation is at most four. The whole normalized cone in question lies at physical time less than one for large $M$.

For clarity, \eqref{eq:BRT4} bounds the quantity $b_0$ of \eqref{eq:FAR3} by $\sqrt aP^C$, also if the suprema are taken over the whole balls. Indeed, $V^A$ is a sum of polynomials of degree $r$ times translations of order $r$, $0\le r\le m$, with constant spin matrices. When $c$ of the derivatives to its left fall on the polynomial, the extra size in the estimate is at most $(aRP^C)^{r-c}$ apart from a fixed power of $1+j_I$ and $P^C$. Here $0\le c\le r$, $j_I=l+|\beta|$ as in \eqref{eq:FAR2}, and the extra fixed derivatives on $\tilde u$ in \eqref{eq:BRT4} cost at most such powers after division by $(j_I!)^2$. The other translation factors contribute $(aP^C)^{j_I}$, absorbing $\epsilon^{-l}$ by an increase of the fixed exponent on $P$. Since $aRP^C\ll1$, all index sums are bounded as asserted. In particular, this background contributes at most $\sqrt{aR}P^C$ to the incoming far estimate.

\medskip
\noindent\textbf{Step 1. Return in the physical frame.} We first consider the region of \eqref{eq:SBM8}. At a fixed time on this part we take a word $I$ of length $j$ in the $D_i$. By the shell estimate in the proof of \eqref{eq:SBM10},
\begin{equation}\label{eq:BRT5} %
\|D^Iw(t)\|_\infty\le P^C(j!)^2\sqrt a/t.
\end{equation}
Indeed, we integrate the radial derivative from the inner edge of the shell and use two more simultaneous rotations on the sphere. These rotations appear on the left of $D^I$ as in \eqref{eq:SBM2}. Thus no commutation cost depending on the length of the word occurs. We have dropped the favorable factor $e^\Theta$ from \eqref{eq:SBM6} and \eqref{eq:SBM8}. We use the right inverse for the $D_i$ and $t\ge aR/P^C$ to obtain
\[
|\partial^jw|\le(P^C/a)^{j+1}(j!)^2.
\]
This and \eqref{eq:SBM3} suffice on the exterior.

In the normalized region, \eqref{eq:FAR10} with $\alpha=A=0$ and $l=0$ gives
\[
|\partial^jz_F(s)|\le N^{C(j+1)}(j!)^2\eta/s\qquad(T\le s\le R).
\]
For the inner region \eqref{eq:RGEV4}--\eqref{eq:RGEV5} give
\[
|\partial^jz_G(s)|\le N^{C(j+1)}(j!)^2\eta\qquad(0<s\le T).
\]
Here we take the total cutoff at least $\max(N^2,2j+8)$ for each fixed $j$, and use $m_j^{-1}\le\exp(C(j+1)/N)$ on the weighted part of \eqref{eq:RGEV4}. The free wave obeys the same polynomial bound without $\eta$, directly by \eqref{eq:RSTP2} and \eqref{eq:FRPA2}. We include the background by \eqref{eq:BRT4} on the far region. Changing back to physical variables costs at most $(P^C/a)^{j+1}$ for the field and $j$ translations, which proves \eqref{eq:BRT1}, since $\log(1/a)=(1+o(1))\sqrt M$. For the low fixed orders we use $\sqrt M=o(N^{1/8})$. For all orders we use $\sqrt M=o(N^{1/3})$. Both comparisons hold for $B>4$.

\medskip
\noindent\textbf{Step 2. Normalized ray bounds.} For the far error we use the projected flux in \eqref{eq:FAR4} directly, taking $l=0$ and just the simultaneous rotations through order $m$ in \eqref{eq:FAR2}. We obtain
\begin{equation}\label{eq:BRT6} %
\sum_{|A|\le m}\int_T^R\int_{\Sph}|Q\Omega^Az_F(s,s\omega)|^2s^2\,d\omega\,ds\le N^C\eta^2.
\end{equation}
On restriction to the sphere each spin rotation commutes with $Q$ by simultaneous covariance. The corresponding words control $H^m_\omega$ of $Qz_F$, since the ordinary rotations span the tangent space and differ by constant matrices from the spin ones. Removing $s^2\ge T^2$ and using $H^m(\Sph)\subset C^{m-2}$ proves the second bound of \eqref{eq:BRT2}. This step has no loss depending on $R$. For $\tilde u$ on the far region we apply \eqref{eq:BRT4} with the factors $s^j$ needed for angular derivatives, using $aRP^C\ll1$, and integrate over length at most $R$. For $z_G$ on the remaining region we use the fixed orders of its supremum bound already proved and the polynomial upper bound $T$ for both the angular factors and the interval length. This proves \eqref{eq:BRT2}. The free term vanishes in the indicated disk for $s\ge T$, since its two radiation supports lie close to $\pm e_1$ and $q=-s(1-\omega\cdot\nu)$ on the ray.

Finally, the single-path calculation of \eqref{eq:FRPA5} on the ray gives $\sup_\omega\|b_p(\cdot,\omega)\|_{L^2_s}\le C\sqrt N$, by \eqref{eq:RSTP2} with the $L^1$ angular majorant. Here $I-\alpha\cdot\omega=2Q$ on the path. The rank-one difference bound and the Cauchy--Schwarz inequality prove \eqref{eq:BRT3}, including its scalar version. All the ray comparisons refer to the same normalized spin frame.
\end{proof}
\section{Iteration with smooth data on the top ball}\label{sec:iteration}
%

We put the estimates together in a single physical cone
\[
K=\{(t,x):0\le|x|\le t\le2\}.
\]
The constants in the estimates below are uniform in the step. In particular, the old solution enters only through the bounds specified at that step. This uniformity is needed when the initial large parameter is fixed once for the infinite sequence.

\subsection{Scales and conventions}

We choose a large integer $N_0$, and set $a_0=d_0=1$. For each step $n\ge1$ we write
\begin{equation}\label{eq:SMC1} %
\begin{aligned}
M&=N_{n-1},\qquad N=N_n=M^{128},\qquad a=a_n=a_{n-1}e^{-\sqrt M},\qquad d=d_n=d_{n-1}e^{-M^{1/4}},\\
R&=R_n=e^{\sqrt M/6},\qquad P=e^{M^{1/3}},\qquad T_{\rm in}=N^{16},\qquad \gamma=N^{-4},\qquad \epsilon=N^{-40},\\
t_n&=\ell_n/D_{0,n}=a_n(1+d_n^2)/(2d_n^2),\qquad I_n=[t_n/2,3t_n].
\end{aligned}
\end{equation}
Here $\ell_n$ and $D_{0,n}$ are as in \eqref{eq:BMG1}--\eqref{eq:BMG2} with $\lambda=a_n$. The number $M$ in \eqref{eq:RSTP1} is local to the real splitting and there means $N^2$, independently of the preceding integer $M$ in \eqref{eq:SMC1}. Likewise, in the tail and inner estimates the exponents denoted by $P,Q$ are fixed constants, and the time called $T$ there is $T_{\rm in}$. Products $P^C$ in this section always refer to \eqref{eq:SMC1}.

The sums in $-\log a_n$ and $-\log d_n$ are asymptotic to their last terms, uniformly as $N_0\to\infty$. For instance, the earlier terms in the first sum are at most $2M^{1/256}$, by geometric comparison. Thus \eqref{eq:SBM1} holds, $d^{\pm1},a_{n-1}^{-1},N^C\le P^{C'}$ for every fixed $C$, and $\log(P^C)=o(\sqrt M)$. The intervals $I_n$ lie below one and are disjoint, with $t_{n+1}/t_n\to0$. We will have $T_{\rm in}<R$ and $t_nR\le aRP^C<1$.

\subsection{Inductive assertion}

We construct smooth solutions $v_n$ of \eqref{eq:FSTA1} on $K$, with $v_0=0$. The sums of free terminal data are formed in a single spin frame. We also keep a constant symmetry $G_n$ of \eqref{eq:MVP1}, starting at $G_0=I$. For the estimates at step $n$ the old solution is $u=G_{n-1}v_{n-1}$. The output $u_{\rm new}=G_nv_n$ satisfies
\begin{equation}\label{eq:SMC2} %
\sup_K|\partial^ju_{\rm new}|\le\exp(N^{1/8}(j+1))(j!)^2\qquad(j\ge0).
\end{equation}
This applies to any ordinary spacetime word. In the projected coordinates of \eqref{eq:GNT2} let
\[
r_n(t)=\sqrt{\zeta(t)}\,\beta P_{-e_3}u_{\rm new}(t,te_3).
\]
There is a profile $b_{*,n}$ from \eqref{eq:RTPA2} at integer $N$, in one of the two coordinates with arbitrary constant phase, such that
\begin{equation}\label{eq:SMC3} %
\begin{aligned}
\|r_n-t_n^{-1/2}b_{*,n}(\cdot/t_n)\|_{L^2(I_n)}&\le N^{-20},\\
\int_0^{t_n/2}|r_n|^2\,dt\le N^{-20},\qquad &\int_{3t_n}^2|r_n|^2\,dt\le N^{1/12}.
\end{aligned}
\end{equation}
In addition, both $G_n$ and its inverse have operator norm at most two. To see the uniformity we keep the stronger bound $\prod_{i=0}^{n-1}(1+CN_i^{-19})$ for each, for one fixed $C$.

\begin{proposition}\label{prop:SMC} %
For all sufficiently large $N_0$ the construction with \eqref{eq:SMC1}--\eqref{eq:SMC3} is possible at every step. The sequence converges in every $C^j$ norm on the closed portions $K\cap\{t\ge c\}$ for each $c>0$. Its limit is unbounded on the side of $K$ near the vertex.
\end{proposition}

\begin{proof}
\textbf{Step 1. Old estimates and choice of the terminal addition.} For $n>1$ the old solution satisfies \eqref{eq:SBM3} by \eqref{eq:SMC2}. It satisfies \eqref{eq:BCH1} by \eqref{eq:SMC3} with $[t_-,t_+]=I_{n-1}$ and $\tau=1/t_{n-1}$. Indeed, differentiating in the stereographic chart through order nine uses the same number or fewer ordinary derivatives, with bounded factors since $t\le2$. The square root of the cutoff is independent of the angle. Thus the angular cost is at most $\exp(CM^{1/8})$, as required.

In this frame we choose the terminal addition by \eqref{eq:BCH5}--\eqref{eq:BCH10}. The active coordinate of the old profile is the dominant source coordinate of the new pair. For $n=1$ we take $\Gamma=b=0$ in \eqref{eq:SBM4}, the identity transfer, any one unit chiral coordinate $Y$, and $H=I$ in \eqref{eq:BCH6}. In this case the steps starting at \eqref{eq:BCH7} apply directly. In particular, \eqref{eq:SBM6}--\eqref{eq:SBM7} hold with zero exponential weight exponent. The first terminal addition needs no small bound in a fixed Sobolev space.

We denote by $w$ the change to $u$ with this addition at time two. In the fixed physical frame the prescription is
\begin{equation}\label{eq:SMC4} %
v_n(2)=v_{n-1}(2)+G_{n-1}^{-1}w(2),\qquad v_n=v_{n-1}+G_{n-1}^{-1}w,\qquad G_n=\xi_nHG_{n-1}.
\end{equation}
Here $H$ is the constant map of \eqref{eq:BCH6} and $\xi_n$ is the unit complex phase following \eqref{eq:BMG12}. Both commute as real operators with the free evolution and with the spin Lorentz action. The map $H$ and its inverse have norm at most $1+CM^{-19}$ by \eqref{eq:BCH6}, and $\xi_n$ is orthogonal. This proves the product bound once $N_0$ is large. The sharp estimate during transmission uses $u$ before the new change $\xi_nH$. On spinors projected by $P_\omega$, $H$ acts as in \eqref{eq:MVP1}. On coefficients of the form $\beta P_{-\omega}u$ its action is $H^{-t}$, since $H^t\beta H=\beta$ with real transpose. In particular, the norm comparisons made below hold for both types of quantities.

\medskip
\noindent\textbf{Step 2. Propagation on the three regions.} We use $k=8$ in \eqref{eq:SBM2} and \eqref{eq:BCH9} for the directions of differentiation. By \eqref{eq:BCH3}, the majorant holds on all of \eqref{eq:SBM5} down to half the minimum physical time on the cut $s=R$. Indeed, $P^CR^{-1/2}=o(d)$. The sharp comparison \eqref{eq:SBM8} supplies the smooth solution through this cut. We apply \eqref{eq:BEN1}--\eqref{eq:BEN5} with the new symmetry $\xi_nH$ in addition to the Lorentz spin map. Thus the normalized full solution is
\[
\widetilde v=\ell_n^{1/2}H_{d_n}G_nv_n
\]
in the coordinates $(s,X)$ of \eqref{eq:BMG1}. The free field $p$ in these coordinates comes from transporting the primitive to zero in the old ray equation, applying $H$ and transforming by \eqref{eq:BMG12}, including $\xi_n$. The old field in \eqref{eq:FAR3} is $\ell_n^{1/2}H_{d_n}\xi_nHu$. Their sum is compared to $\widetilde v$ in \eqref{eq:BEN3}.

We use $m=6$ and $C_*=4$ in \eqref{eq:FAR2}, taking all ordinary translations and $0\le l\le N^2$. The profile bounds \eqref{eq:FAR1} and \eqref{eq:RSTP2} hold by \eqref{eq:BCH7}--\eqref{eq:BCH8} and \eqref{eq:BMG11}--\eqref{eq:BMG12}, with $\lambda_{\rm mix}=e^{-M^{1/6}}$. For example, for \eqref{eq:FAR1} one can use the normalized indicator of slightly enlarged rectangles to bound all fixed angular derivatives of the bumps after taking out the allowed powers of $N$. The constants in these bounds can be fixed before $N_0$. In the normalized region $\zeta=1$ and the mass is $\ell_n\mu$. By \eqref{eq:BEN5} the cost in \eqref{eq:FAR3} is at most
\begin{equation}\label{eq:SMC5} %
P^C(R^{-1/2}+\sqrt{aR})+e^{-M^{1/6}}\le2e^{-M^{1/6}}.
\end{equation}
Each term is smaller than any fixed inverse power of $N$. In particular, \eqref{eq:FAR4} holds down to $T_{\rm in}$. On that slice we take $\alpha=A=0$ in \eqref{eq:FAR2} and retain all of $\beta$. The array then has exactly the weights $w_\gamma$ of \eqref{eq:RGEV1} with both ordinary exponents equal to four. To estimate $\widetilde v-p$ we add back the old field. The additional cost is at most $CT_{\rm in}^{3/2}P^C\sqrt a$ by \eqref{eq:BRT4}. Thus \eqref{eq:RGEV2} applies, with the full time jets at the top and transverse cutoff $N^2$. If the dominant source is lower, we interchange the real subspaces as in \eqref{eq:RSTP2}. This gives a smooth solution down to the vertex. The pieces agree by local uniqueness, including across the spacelike cut by the Lorentz transformation of the equation. All differentiations at each cut use the jets of the actual equation.

Both incident errors in \eqref{eq:BRT1}--\eqref{eq:BRT3} sum to at most $CN^Ce^{-M^{1/6}}$. Therefore \eqref{eq:BRT1}, also after the bounded constant symmetry, gives \eqref{eq:SMC2}, since $C\sqrt M=o(N^{1/8})$. The error $\delta_*$ in \eqref{eq:BRT2} is at most $N^{-100}$ for large $N_0$. These comparisons are uniform in $n$. Only a fixed finite number of polynomial losses occurs in going from \eqref{eq:SMC5} to \eqref{eq:BRT2}.

\medskip
\noindent\textbf{Step 3. The trace of the output.} On the receiving line the Lorentz change takes $te_3$ at time $t$ to $-se_2$ at time $s=t/t_n$. Its action on $\beta P_{-e_3}$ applied to the field includes the factor $\sqrt{t_n}$ and the isometry $E(e_3)$ of \eqref{eq:BMG2}. This exactly preserves the ray $L^2$ norm under the time change. We undo this isometry on the two traces in \eqref{eq:BRT2}. By \eqref{eq:BMG8}--\eqref{eq:BMG10} the free trace then equals the prescribed $b_{*,n}$ up to an error of size $C\sqrt N\lambda_{\rm mix}$ on the second component, supported on $1\le s\le2$. The common phase $\xi_n$ can be included in $n_0$ of \eqref{eq:RTPA2}. In physical variables this gives
\begin{equation}\label{eq:SMC6} %
\big\|r_n-t_n^{-1/2}b_{*,n}(\cdot/t_n)\big\|_{L^2(0,t_nR)}\le N^{-100}+C\sqrt N\,e^{-M^{1/6}}\le N^{-90}.
\end{equation}
In particular, the first two assertions of \eqref{eq:SMC3} follow.

It remains to control the part above $t_nR$. On the entire cone the exact support property of the $n$th difference is
\begin{equation}\label{eq:SMC7} %
v_n(t,x)\neq v_{n-1}(t,x)\quad\Longrightarrow\quad x\cdot\nu\ge t-2a_n\quad\text{for some source direction $\nu$ of step $n$}.
\end{equation}
Indeed, any point $y$ in its support at time two has $y\cdot\nu\ge2-2a_n$ by the free formula. If $|x-y|\le2-t$ this gives the assertion. The domain of dependence at every such $(t,x)$ lies inside the cone up to time two. On the two source disks $1-\nu_3\ge cd_n^2$ with a fixed $c>0$ by \eqref{eq:BMG4}. Therefore the difference vanishes at $x=te_3$ whenever $t>C_2t_n$ for a fixed $C_2$, in particular for $t\ge t_nR$. In this range only the preceding solution contributes, in the new spin coordinates. Its total squared ray norm before that change is at most $C_hM$ by \eqref{eq:SMC3} and $\int|b_{*,n-1}|^2=8\pi M/|h|$, or zero at the first step. The new symmetry costs at most two in norm. Adding the error from \eqref{eq:SMC6} outside $I_n$ gives the last bound in \eqref{eq:SMC3}, since $M=o(N^{1/12})$. This closes the induction.

\medskip
\noindent\textbf{Step 4. The limit and its restriction to the side.} We fix $0<c<2$ and a derivative order $j$. For all sufficiently late steps the exterior estimate covers the entire region $t\ge c$, and there $\Theta\ge8\pi M$ by \eqref{eq:BCH3}, since $3t_{n-1}<c$. The radial integration in \eqref{eq:BRT5} keeps the factor $e^{-\Theta}$ at the time in question. Undoing the scaled translations with their right inverse and using \eqref{eq:SMC4} gives
\begin{equation}\label{eq:SMC8} %
\sup_{K\cap\{t\ge c\}}|\partial^j(v_n-v_{n-1})|\le C_c(P^C/a)^j(j!)^2P^C\sqrt a\,e^{-8\pi M}.
\end{equation}
The series converges at every fixed order. Consequently $v=\lim v_n$ solves \eqref{eq:FSTA1} on the entire positive-time cone and is smooth up to its lateral boundary away from zero. In particular, $v(1)$ is smooth on the closed ball. By \eqref{eq:SMC7} no later step changes the physical field on $\{(t,te_3):t\in I_n\}$, since $C_2t_{n+1}<t_n/2$ for large enough $N_0$. Thus by \eqref{eq:SMC3}, $\zeta=1$ and the norm bound on $G_n$,
\begin{equation}\label{eq:SMC9} %
\int_{I_n}|P_{-e_3}v(t,te_3)|^2\,dt\ \ge\ \frac14\Big(\sqrt{8\pi N_n/|h|}-N_n^{-20}\Big)^2.
\end{equation}
In particular, the field is unbounded on the indicated side. Continuity from the interior gives the same unboundedness in the open cone. This completes the proof.
\end{proof}
\section{Compactly supported Cauchy data and proof of Theorem~\ref{thm:main}}\label{sec:cauchy}
%

In this section we transfer the solution constructed in Proposition~\ref{prop:SMC} to the Cauchy problem for \eqref{eq:Soler} and prove Theorem~\ref{thm:main}.

We fix any real mass $m$, any real $g\neq0$ and any upper bound $T>0$ with $|m|T\le1$. We use $\mu=-Tm$ and $h=-g$ throughout the preceding construction. For the physical time $t$ and point $y$ we put
\begin{equation}\label{eq:SMC10} %
\psi(t,y)=T^{-1/2}v(1-t/T,-y/T),\qquad 0\le t<T,\qquad |y|\le T-t.
\end{equation}
The two sign reversals multiply the operator $L$ by $-1/T$. The cubic term has the same total dilation factor as $L$ on the field, and $\zeta=1$ throughout this region. Thus
\begin{equation}\label{eq:SMC11} %
i\partial_t\psi=-i\alpha\cdot\nabla_y\psi+(m+g\psi^\dagger\beta\psi)\beta\psi.
\end{equation}
The side integrals in \eqref{eq:SMC9} are unchanged in magnitude by this dilation, on $t\in T(1-I_n)$, $y=-(T-t)e_3$.

\begin{theorem}\label{thm:SMC12} %
For every such $m,g,T$, equation \eqref{eq:SMC11} for commuting spinors has a datum $\psi_0\in C_c^\infty(\R^3;\C^4)$ whose maximal forward smooth lifespan $T_*$ is positive and at most $T$. One has
\begin{equation}\label{eq:SMC12} %
\int_0^{T_*}\|\psi(t)\|_\infty^2\,dt=\infty,\qquad \lim_{t\uparrow T_*}\|\psi(t)\|_{H^2}=\infty.
\end{equation}
\end{theorem}

\begin{proof}
We extend the restriction of \eqref{eq:SMC10} at time zero smoothly and compactly from $|y|\le T$. For explicitness, let $g_j(\omega)$ be its outward radial derivatives of order $j$ at $T\omega$, which are smooth on the sphere by \eqref{eq:SMC8}. On the outside $r=T+\rho$ we use
\[
\sum_{j\ge0}g_j(\omega)\frac{\rho^j}{j!}\chi_0(\rho/\delta_j)
\]
with a smooth cutoff $\chi_0$ equal to one near zero and vanishing for arguments above one. We choose $0<\delta_j<T$ so that the $C^{j-1}$ norm of the $j$th term for $j\ge1$ is at most $2^{-j}$. This is possible by the remaining positive power of $\delta_j$ in every derivative. The series converges at every order, has all the required jets, and gives a compactly supported extension $\psi_0$.

Any smooth solution through time $T$ with this datum must agree with \eqref{eq:SMC10} inside the cone up to every time strictly below $T$, by finite speed of propagation. It agrees also on the side by continuity. Smoothness on the compact cone through time $T$ contradicts \eqref{eq:SMC9}. This proves the upper bound for the maximal lifespan. In particular, a possible earlier breakdown elsewhere does not create a missing case in the argument.

For completeness, we recall that $H^2(\R^3)$ is an algebra and that the linear Dirac evolution is unitary on it, so Duhamel iteration gives a positive local lifespan bounded below on bounded sets in $H^2$. Higher regularity persists on these intervals. Indeed, the differentiated energy estimate at integer $k\ge2$ gives
\[
\|\psi(t)\|_{H^k}\le\|\psi_0\|_{H^k}\exp\Big(C_k|g|\int_0^t\|\psi(\tau)\|^2_\infty\,d\tau\Big).
\]
One uses the product estimate obtained at each total order $j\le k$ by placing the factor of order $a$ in $L^{2j/a}$ for $a>0$ and interpolating between $L^\infty$ and the $j$th derivative in $L^2$. For $j=0$ one uses one $L^2$ factor. The linear part has zero real energy pairing. Local existence and the bound at $k=2$ now imply both claims in \eqref{eq:SMC12}.
\end{proof}

\begin{proof}[Proof of Theorem~\ref{thm:main}]
Theorem~\ref{thm:main} is Theorem~\ref{thm:SMC12}. Indeed, given $m,g,T$ with $g\neq0$ and $|m|T\le1$, Proposition~\ref{prop:SMC} applied with $\mu=-Tm$ and $h=-g$ provides the solution $v$ of \eqref{eq:FSTA1} on the cone $K$, and \eqref{eq:SMC10}--\eqref{eq:SMC12} transfer it to the Cauchy problem for \eqref{eq:Soler}.
\end{proof}

\begin{remark}\label{rem:scope}
The construction places an upper bound on the first singular time for compactly supported data. It does not locate the first singularity in the whole space or give an asymptotic profile there. The side of the explicit cone and the vertex refer to the solution determined by the data on the ball, independently of the exterior extension.
\end{remark}

\section{Thin initial shells at fixed physical time}\label{sec:shells}

The smallness in the following consequence of \eqref{eq:SMC12} is obtained while keeping the upper bound on the lifespan fixed. We quantify the size of the gradient as well, since the data are large in the critical norm.

\begin{proposition}\label{prop:THC} %
Fix $m,g,T$ as in \eqref{eq:SMC10}. As $N_0$ tends to infinity through the integers, we write
\[
a=a_1=e^{-\sqrt{N_0}},\qquad d=d_1=e^{-N_0^{1/4}},\qquad N=N_1=N_0^{128}.
\]
There are smooth compactly supported data $\psi_0$ satisfying \eqref{eq:SMC12} with $0<T_*\le T$ such that
\begin{equation}\label{eq:THC1} %
\begin{aligned}
&\supp\psi_0\subset\{y:T(1-2a)\le|y|\le T(1+a)\},\\
&\|\nabla\psi_0\|_2\asymp d^{-1}N^{45/2}.
\end{aligned}
\end{equation}
For every fixed $1\le p\le\infty$ and $0\le s<1/2+1/p$ these same data satisfy
\begin{equation}\label{eq:THC2} %
\|\psi_0\|_{W^{s,p}}\le a^{1/2+1/p-s-o(1)}\longrightarrow0.
\end{equation}
We use $1/\infty=0$, the usual derivative norms at integer orders and difference quotient seminorms for the fractional part otherwise. In particular, the norms tend to zero in $H^s$ for every $s<1$, in $L^\infty$, in $C^{0,\alpha}$ for every $0<\alpha<1/2$, and in $W^{1,p}$ for every $1\le p<2$. Both the charge and the absolute value of the Hamiltonian tend to zero.
\end{proposition}

\begin{proof}
\textbf{Step 1. The restriction to the ball and its gradient.} We work first on the unit ball at working time one. The change of variables in \eqref{eq:SMC10} has fixed scale and preserves the gradient $L^2$ norm. We denote by $f$ the restriction of $v(1)$ to that ball. By \eqref{eq:SBM5} it vanishes for $|x|<1-2a$. The first increment has the estimate
\begin{equation}\label{eq:THC3} %
\|\nabla^jv_1(1)\|_{L^\infty(B_1)}\le P_1^Ca^{1/2-j}\quad(0\le j\le2),\qquad P_1=e^{N_0^{1/3}}.
\end{equation}
In fact \eqref{eq:BRT5} applies at time one with $\Theta=0$ for the first increment. Undoing each of the at most two scaled translations costs $P_1^C/a$. In every later increment the factor $e^{-8\pi N_{n-1}}$ in \eqref{eq:SMC8} is present already at time one, by the location of $I_{n-1}$. The other factors there are at most $\exp(C\sqrt{N_{n-1}})$ at these three fixed orders. Thus the later sum costs at most $\exp(-4\pi N_1)$ in $C^2(B_1)$ for large $N_0$. Consequently \eqref{eq:THC3} holds for $f$ as well.

For the lower bound we retain the spatial gradient array of \eqref{eq:SBM8} at time one with both words empty. The old background is zero, so the projected generator vanishes by $P_\omega\beta P_\omega=0$, including for nonzero mass. The transported primitive therefore has the original radial derivative $F_1^{\rm top}$ of \eqref{eq:BCH8}, with a unit chiral vector for the initial step. Hence
\begin{equation}\label{eq:THC4} %
\Big\|\nabla v_1(1)-\frac\omega{r\sqrt a}F_1^{\rm top}((r-1)/a,\omega)\Big\|_{L^2(B_1)}\le P_1^C\sqrt a.
\end{equation}
Here $r=|x|$, $\omega=x/r$, and the displayed field is taken to be zero off the shell. One can use one as the lower endpoint in \eqref{eq:SBM8}. The displayed principal gradient has norm exactly $\|F_1^{\rm top}\|_2$ by $dr=a\,dq$ and its negative support.

Both the real map $C_*$ of \eqref{eq:BMG10} and its inverse are bounded independently of the large parameters. The sum of the squared $L^2$ norms of the two scalar profiles is therefore comparable to $\int|b_*|^2=8\pi N/|h|$. The physical bumps in \eqref{eq:BMG4} have disjoint supports and satisfy, for $l=1,2$,
\[
\int\chi_l(\nu)^2\,d\nu=\int D(\nu)^{-2}\widetilde\chi_l(\nu')^2\,d\nu'\asymp d^{-2}(\gamma\epsilon)^{-1},
\]
since $D\asymp d$ on the supports and the two normalized bumps have integral one with the fixed shapes specified there. The radial dilation $\rho$ stays between two positive constants. By \eqref{eq:BCH8} we get
\begin{equation}\label{eq:THC5} %
\|F_1^{\rm top}\|_2\asymp d^{-1}\sqrt{N/(\gamma\epsilon)}=d^{-1}N^{45/2},
\end{equation}
using $\gamma=N^{-4}$ and $\epsilon=N^{-40}$. By \eqref{eq:THC4} and the small later sum, this is also the size of $\|\nabla f\|_{L^2(B_1)}$. In particular, the lower bound holds for every extension, independently of its behavior outside the ball.

\medskip
\noindent\textbf{Step 2. Extension with controlled costs.} We use an exterior collar $r=1+\rho$ and a smooth cutoff $\chi$ equal to one near zero and vanishing for arguments above $1/4$. On that collar we first take
\[
\chi(\rho/a)\big(6f((1-\rho)\omega)-8f((1-2\rho)\omega)+3f((1-3\rho)\omega)\big).
\]
This matches all radial jets through order two, since the three coefficients have moments one against $(-j)^l$, $j=1,2,3$, for $l=0,1,2$. The radii involved are comparable to one, and the cutoff scales give exactly \eqref{eq:THC3} through order two on the collar. The gradient $L^2$ cost there is at most
\[
C\big(\|\nabla f\|_{L^2(B_1)}+a^{-1}\|f\|_{L^2(B_1)}\big)\le C'\|\nabla f\|_{L^2(B_1)}.
\]
Indeed, the three radial changes have bounded Jacobians in both directions, and radial integration from $1-2a$ bounds the $L^2$ norm of $f$ by $Ca$ times its gradient norm.

For each $l\ge3$ we correct the remaining $l$th radial jet by a term $g_l(\omega)\rho^l\chi(\rho/\delta_l)/l!$ as in the proof of Theorem~\ref{thm:SMC12}, with $g_l$ the missing jet. We choose $0<\delta_l<a$ so that the $C^{l-1}$ norm is at most $2^{-l}a$. The sum is smooth with the required jets and costs at most $a$ in $C^2$. This gives a smooth extension with \eqref{eq:THC3} and the gradient bounds \eqref{eq:THC1} after the fixed physical change of variables. The cone argument in the proof of Theorem~\ref{thm:SMC12} is unchanged.

\medskip
\noindent\textbf{Step 3. Norms below the scaling.} The support has volume $O_T(a)$ and $P_1^C=a^{-o(1)}$. Thus for $j=0,1,2$,
\[
\|\nabla^j\psi_0\|_p\le a^{1/2+1/p-j-o(1)}.
\]
For $s=j+\alpha$, $0<\alpha<1$ in \eqref{eq:THC2}, we use the translation difference bound by the minimum of $2\|\nabla^j\psi_0\|_p$ and the translation length times $\|\nabla^{j+1}\psi_0\|_p$. Splitting the fractional seminorm at length $a$ gives \eqref{eq:THC2}, using the supremum version when $p=\infty$. Negative Sobolev orders follow from $L^2$. Finally, the charge is $\|\psi_0\|_2^2$ and the absolute value of the Hamiltonian is bounded by
\[
C\|\psi_0\|_2\|\nabla\psi_0\|_2+\big(|m|+|g|\|\psi_0\|_\infty^2/2\big)\|\psi_0\|_2^2.
\]
These quantities vanish in the limit by the bounds already proved.
\end{proof}

\section{Critical norms inside the explicit cone}\label{sec:critical}
%

In this section we show that the critical norms of the solution constructed in Section~\ref{sec:iteration} blow up at the vertex of the cone. We use $v$, the finite stages $v_n$ and the scales of \eqref{eq:SMC1}--\eqref{eq:SMC9}. For a spinor $u$ we put
\[
\|u\|_{L^{6,\infty}(B_t)}=\sup_{\rho>0}\rho\,|\{x\in B_t:|u(x)|>\rho\}|^{1/6}.
\]

\begin{proposition}\label{prop:CRBM} %
For all sufficiently large $n$ one has
\begin{equation}\label{eq:CRBM1} %
\begin{aligned}
\|v(t_n/2)\|_{L^{6,\infty}(B_{t_n/2})}&\ge c\,d_n^{-1/3},\\
\inf_{t_n/2\le t\le t_{n-1}/2}\|\nabla v(t)\|_{L^2(B_t)}&\ge c\,d_n^{-1}N_n^{-1}.
\end{aligned}
\end{equation}
In particular, as $t\downarrow0$, we have
\begin{equation}\label{eq:critical-oscillation}
\begin{aligned}
\lim_{t\downarrow0}
\|\nabla v(t)\|_{L^2(B_t)}&=\infty,\\
\limsup_{t\downarrow0}
\|v(t)\|_{L^{6,\infty}(B_t)}&=\infty,\\
\liminf_{t\downarrow0}
\|v(t)\|_{L^6(B_t)}&=0.
\end{aligned}
\end{equation}
Consequently, both the strong and weak $L^6$ norms
have infinite limit superior and zero limit inferior.
\end{proposition}

\begin{proof}
\textbf{Step 1. A physical slice in the normalized coordinates.} We fix one large step and abbreviate $a=a_n$, $d=d_n$, $N=N_n$, $M=N_{n-1}$, $\ell=\ell_n$, $R=R_n$, $T_0=T_{\rm in}$. We write $\Lambda=\Lambda_d$ and $H=H_d$ from \eqref{eq:BMG1}. Then
\begin{equation}\label{eq:CRBM2} %
\begin{aligned}
t&=\ell A(s+b\cdot X),\qquad A=(\Lambda^{-1})^0{}_0=\kappa^{-1},\qquad |b|^2=1-\kappa^2,\qquad b\cdot e_1=0,\\
\frac t{t_n}&=(1+d^2)(s+b\cdot X),\qquad dx=\frac{\ell^3}A\,dX\quad(t\text{ fixed}),\\
(H^{-1})^\dagger H^{-1}&=A(I+\alpha\cdot b).
\end{aligned}
\end{equation}
Indeed, $\Lambda^{-1}(1,\pm e_1)$ has time component $1/\kappa$ for both signs by \eqref{eq:BMG2}--\eqref{eq:BMG3}. This gives $A$ and the orthogonality of $b$, while the Minkowski norm of the time row gives $|b|$. We use $D_0/\kappa=1+d^2$ and the spacetime Jacobian $\ell^4$ for the second line. For the last line, the upper block of $(H^{-1})^\dagger H^{-1}$ represents the time component of the inverse Lorentz map under the trace pairing with $sI+X\cdot\sigma$ divided by two. Thus it is $A(I+b\cdot\sigma)$. The lower block is its inverse, equal to $A(I-b\cdot\sigma)$.

Let $p$ denote the actual free comparison wave in the new coordinates, including the phase chosen in \eqref{eq:SMC4}. For an arbitrary normalized field $z$ we let
\[
\cL z(t,x)=\ell^{-1/2}H^{-1}z(s,X).
\]
By \eqref{eq:CRBM2}, for a measurable part of a physical slice and the corresponding part of its graph $s=t/(\ell A)-b\cdot X$,
\begin{equation}\label{eq:CRBM3} %
\int|\cL z|^2dx=\ell^2\int z^\dagger(I+\alpha\cdot b)z\,dX.
\end{equation}
Thus this comparison uses the charge flux itself, even as $|b|$ tends to one.

\medskip
\noindent\textbf{Step 2. A region with only one free beam.} There is a $\tau\in(1,2)$ for which $|b_*(\tau)|\ge c\sqrt N$ by \eqref{eq:RTPA2}. By \eqref{eq:BMG9}--\eqref{eq:BMG10} at least one scalar profile satisfies $|f_l(\tau)|\ge c'\sqrt N$. We write $\nu'_l$ for its center $e_1$ or $-e_1$ in the new frame. We take $\eta=3/4$ and put
\[
s_0=\frac{\tau+\eta}2,\qquad X_*=\frac{\eta-\tau}2\nu'_l+\Big(\frac1{2(1+d^2)}-s_0\Big)\frac b{|b|^2}.
\]
This point belongs to the graph of $t=t_n/2$. It satisfies $s_0-X_*\cdot\nu'_l=\tau$ and $s_0+X_*\cdot\nu'_l=\eta$. Moreover, $s_0-|X_*|\ge c>0$ uniformly. Indeed, as $d\to0$, $s_0^2-|X_*|^2$ differs by $o(1)$ from $\tau\eta-(\tau+\eta-1)^2/4$, which has a positive minimum for $1\le\tau\le2$.

We consider the portion of this graph given by $|X-X_*|\le c_0/N$ for a small fixed $c_0>0$. On it $|s-s_0|\le c_0/N$. In \eqref{eq:BMG12} combined with \eqref{eq:FRPA2}, the scalar argument for the other beam is $\eta+O(c_0/N+\gamma)<1$, so that beam vanishes. For the selected beam the argument is $\tau+O(c_0/N+\gamma)$. Consequently, its scalar value differs from $f_l(\tau)$ by at most $C\sqrt N(c_0+N\gamma)$ by \eqref{eq:BMG11}. By \eqref{eq:BMG3}, \eqref{eq:BMG6} and \eqref{eq:BMG12}, its angular vector after extracting the bump and the factor $\sqrt2$ differs by $O(\gamma+N^{-2})$ from a fixed unit vector in $P_{\nu'_l}\C^4$. Indeed, we use the central value of the isometry, the unit input with phase $X_0$ of \eqref{eq:BMG6} and the constant phase of \eqref{eq:SMC4}. Since the bump has integral one, $p$ differs from $\sqrt2f_l(\tau)$ times this unit vector by at most $C\sqrt N(c_0+N\gamma+N^{-2})$.

On this projected space the norm gain of $H^{-1}$ is exactly $\kappa^{-1/2}$ by \eqref{eq:CRBM2} and $b\cdot\nu'_l=0$. On the full space $\|H^{-1}\|\le\sqrt{2/\kappa}$. We choose $c_0$ small and then $n$ large. We obtain
\begin{equation}\label{eq:CRBM4} %
|\cL p|\ge c\sqrt{N/a},\qquad |\{x\text{ in this graph portion}\}|\ge c\ell^3dN^{-3}.
\end{equation}
The same lower bound up to constants holds for $v_n$ there. In fact $G_nv_n=\cL(p+z_G)$ in this region, and $\|z_G\|_\infty\le N^{-90}$ by the inner estimate in the proof of \eqref{eq:BRT1} and \eqref{eq:SMC5}. Also $\|G_n\|\le2$. Since $s-|X|\ge c>0$ here, \eqref{eq:BMG2} implies $t-|x|\ge c'a$. This excludes every later difference by \eqref{eq:SMC7}. Thus \eqref{eq:CRBM4} for $v_n$ gives the first inequality of \eqref{eq:CRBM1} for $v$, by using half the pointwise lower bound in the weak norm.

\medskip
\noindent\textbf{Step 3. A lower bound up to the first encounter with the far face.} The free field $\cL p$ in physical coordinates has nondecreasing squared $L^2(B_t)$ norm as $t$ increases. Its derivative is twice the integral of the squared $P_{-\omega}$ part over the boundary sphere, by the charge identity. Thus \eqref{eq:CRBM4} gives
\begin{equation}\label{eq:CRBM5} %
\|\cL p(t)\|_{L^2(B_t)}\ge c\ell/N\qquad(t\ge t_n/2).
\end{equation}
We set $t^\dagger=\ell AR(1-|b|)$, the minimum physical time on $s=R$ in the cone. Then $t^\dagger\asymp aR$ and $t_n/2<t^\dagger<t_{n-1}/2$ by \eqref{eq:SMC1}. For $t\le t^\dagger$ every point on the physical cone slice has $s\le R$.

Let $w_n=v_n-v_{n-1}$ in the common physical spin coordinates. In the part $T_0\le s\le R$ of such a slice, $G_nw_n-\cL p=\cL z_F$. By \eqref{eq:CRBM3} this difference on that part has $L^2(dx)$ norm at most $\ell\cF_-(z_F)$. To see this, we integrate the absolute charge inequality of \eqref{eq:FAR3}--\eqref{eq:FAR4} on the normalized cone above the graph and above $T_0$, up to $R$. The lower graph contributes exactly the flux in \eqref{eq:CRBM3} before the factor $\ell^2$. Any lower horizontal and lateral contributions are nonnegative on the same side. Hence \eqref{eq:FAR4} and \eqref{eq:SMC5} give a cost at most $\ell N^{-90}$.

On $s\le T_0$ this difference is $\cL(z_G-\widetilde u)$ with $\widetilde u$ the old field in the new spin frame. By \eqref{eq:BRT4} and the same inner estimate as above, \eqref{eq:CRBM3} bounds the cost by
\[
C\ell T_0^{3/2}(N^{-90}+P^C\sqrt a)=o(\ell/N),
\]
since $|X|\le T_0=N^{16}$ there. Using \eqref{eq:CRBM5} and the norm of $G_n$ gives $\|w_n(t)\|_{L^2(B_t)}\ge c\ell/N$ for $t_n/2\le t\le t^\dagger$. By \eqref{eq:SMC7}, $w_n$ is supported in $t-2a\le|x|\le t$. Throughout this interval $a/t\ll1$. Integrating its radial derivative from the inner edge of the shell yields
\begin{equation}\label{eq:CRBM6} %
\|\nabla w_n(t)\|_{L^2(B_t)}\ge c\,\ell/(aN)\ge c'd^{-1}N^{-1}.
\end{equation}

\medskip
\noindent\textbf{Step 4. The rest of the interval.} For $t^\dagger\le t\le t_{n-1}/2$ we apply \eqref{eq:SBM8} to the increment $G_{n-1}w_n$ with $I,A$ empty and the three spatial indices $\mu$. The principal array has norm exactly $\|\partial_qB(t)\|_{L^2_{q,\omega}}$ on this ball, by $dr=a\,dq$ and $\sum_{j=1}^3|\omega_j|^2=1$. On the two source disks
\[
\sup_z\int_0^{t_{n-1}/2}|r(s,z)|^2\,ds=o(1)
\]
by \eqref{eq:BCH1}--\eqref{eq:BCH2}. Hence the transfer $T(t,0,z)$ and its inverse are bounded by two for these times, uniformly on the disks. At time zero, after a bounded constant symmetry, $\partial_qB(0)$ is exactly \eqref{eq:BMG7} with \eqref{eq:BMG6}. The two disks are disjoint, $\rho\asymp1$ on each, $|Z|\ge1/2$, and $\|\chi_l\|_{L^2_\nu}\ge c/d$ by unit integral and area $O(d^2)$. Also $\sum_l\|f_l\|_2^2\ge cN$ by \eqref{eq:BMG9}--\eqref{eq:BMG10}. Therefore
\[
\|\partial_qB(t)\|_2\ge cd^{-1}\sqrt N.
\]
The error in \eqref{eq:SBM8} is at most $P^C/\sqrt R=o(1)$. Using $\|G_{n-1}\|\le2$ proves \eqref{eq:CRBM6} on this part as well.

On the whole interval under consideration the gradient of $v_{n-1}$ has norm at most $\exp(CM^{1/8})$ by \eqref{eq:SMC2}, which is $o(d^{-1}N^{-1})$. Thus \eqref{eq:CRBM6} holds also for $v_n$ after adjusting the constant. The layer $t-2a_{n+1}\le|x|\le t$ contributes at most $C\sqrt{a_{n+1}}\exp(CN^{1/8})=o(1)$ to this norm of $v_n$, again by \eqref{eq:SMC2}. Off that layer every later difference vanishes by \eqref{eq:SMC7}, so the lower bound holds for $v$. This proves the second inequality of \eqref{eq:CRBM1}. The intervals cover a punctured neighborhood of zero, and $d_n^{-1}/N_n\to\infty$ by \eqref{eq:SMC1}. 

\medskip
\noindent\textbf{Step 5. Oscillation of the critical
Lebesgue norms.}
The first inequality of \eqref{eq:CRBM1}, together with
$d_n\to0$, gives the asserted infinite limit superior.

To establish the zero limit inferior, set
\[
\sigma_n=\sqrt{a_n},\qquad
M_j=N_{j-1},\qquad P_j=\exp(M_j^{1/3}).
\]
By \eqref{eq:SMC1}, for every fixed $C$ and all $j\ge n$,
\[
\frac{a_jR_jP_j^C}{\sqrt{a_j}}
\le
\exp\left(-\frac13\sqrt{M_j}+CM_j^{1/3}\right)
=o(1)
\]
uniformly as $n\to\infty$. Since
$\sqrt{a_j}\le\sigma_n$, the entire slice at time
$\sigma_n$ lies in the exterior region of every
step $j\ge n$.

Applying \eqref{eq:BRT5} at order zero and using
\eqref{eq:SMC4} and $\|G_{j-1}^{-1}\|\le2$, we obtain
\[
\|(v_j-v_{j-1})(\sigma_n)\|_{L^\infty(B_{\sigma_n})}
\le C P_j^C\frac{\sqrt{a_j}}{\sigma_n}.
\]
On the other hand, \eqref{eq:SMC2} gives
\[
\|v_{n-1}(\sigma_n)\|_{L^\infty(B_{\sigma_n})}
\le 2\exp(M_n^{1/8}).
\]
Writing
\[
v=v_{n-1}+\sum_{j\ge n}(v_j-v_{j-1})
\]
and using $|B_{\sigma_n}|^{1/6}\lesssim\sigma_n^{1/2}$,
we conclude that
\begin{align*}
\|v(\sigma_n)\|_{L^6(B_{\sigma_n})}
&\lesssim \sigma_n^{1/2}\exp(M_n^{1/8})
 +\sum_{j\ge n}P_j^C
 \left(\frac{a_j}{\sigma_n}\right)^{1/2}\\
&\lesssim a_n^{1/4}\exp(M_n^{1/8})
 +\sum_{j\ge n}P_j^C a_j^{1/4}\\
&=o(1).
\end{align*}
Indeed, by \eqref{eq:SMC1},
\[
P_j^C a_j^{1/4}
\le\exp\left(CM_j^{1/3}
             -\frac14\sqrt{M_j}\right),
\]
which is summable in $j$, while the first term
also tends to zero.

Finally, the inequality
\[
\|u\|_{L^{6,\infty}(B_t)}
\le\|u\|_{L^6(B_t)}
\]
yields the corresponding conclusions for both norms.
This proves \eqref{eq:critical-oscillation}.

The final claim follows directly from the critical dilation and reflection in \eqref{eq:SMC10}.
\end{proof}

\section*{Acknowledgements}
The authors would like to thank Zihua Guo (Monash), Sergiu Klainerman (Princeton), Zhen Lei (Fudan), Dong Li (Hong Kong), Siyuan Ma (CAS), Yifei Wu (Nanjing), and Zoe Wyatt (Cambridge) for insightful discussions on supercritical PDE's.

\section*{Disclosure of the use of AI}
This is an AI-assisted proof. The key ideas are from AI. 

We quote the 1st sentence of the 1st chapter in the book $A~ Tale~ of ~Two~ Cities$ (was replaced by is): It is the best of times, it is the worst of times....

\section*{Data Availability}
No datasets were generated or analysed in this study.

\section*{Conflict of interest}
The authors declare that they have no conflicts of interest.



\end{document}